\documentclass[final]{siamart251216}
\usepackage{amsmath,amssymb,graphicx}
\newcommand{\norm}[1]{\lVert #1\rVert}
\newcommand{\range}{\operatorname{range}}

\newcommand{\sym}{\operatorname{sym}}
\headers{Sketched tangential rational Krylov methods}{F. Xue and T. Zhang}
\title{Sketched tangential rational Krylov methods for large Sylvester and Riccati equations}
\author{Fei Xue\thanks{School of Mathematical and Statistical Sciences, Clemson University, Clemson, South Carolina 29634, USA (\email{fxue@clemson.edu}).\funding{The first author was supported in part by the National Science Foundation under grant DMS-2608905.}}
\and Tianqi Zhang\thanks{School of Data Sciences, Zhejiang University of Finance and Economics, 18 Xueyuan Street, Hangzhou, Zhejiang 310018, China (\email{tianqiz@zufe.edu.cn}).}}
\begin{document}
\maketitle
\begin{abstract}
Tangential rational Krylov methods limit trial-space growth by selecting combinations of the forcing columns. When the bases remain large, orthogonalization can dominate the solve. We develop sketched methods for large Sylvester and continuous-time algebraic Riccati equations (CARE) with selective basis updates and inexpensive residual estimates. For Sylvester equations, a two-sided error identity separates the effects of rational filters and omitted directions. For CARE, a half-residual identity motivates shifts based on the projected closed loop, and a residual-based test certifies full-order stability under a dissipativity condition. At independently verified residual targets, sketching reduces solve time relative to full-basis modified Gram--Schmidt when orthogonalization cost dominates. The savings are limited if shifted solves dominate. Compared with full-block rational Arnoldi, tangential expansion can reach the target with a substantially smaller basis, particularly when only a few forcing directions span a wide spectral range.
\end{abstract}
\section{Introduction}\label{sec:intro}
We consider large-scale Sylvester and continuous-time algebraic Riccati equations (CARE),
\begin{align}
  AX+XB^T+FG^T &= 0, \label{eq:syl}\\
  AX+XA^T-XCC^TX+FF^T &= 0. \label{eq:care}
\end{align}
In \eqref{eq:syl}, the sparse square matrices \(A\) and \(B\) have orders \(n\) and \(p\), respectively. The forcing factors \(F\in\mathbb R^{n\times r}\) and \(G\in\mathbb R^{p\times r}\) each have \(r\) columns, with \(r\) small relative to \(n\) and \(p\). We seek \(X\in\mathbb R^{n\times p}\) in factored form. In \eqref{eq:care}, \(A\) and \(F\) have the same dimensions as above, and \(C\in\mathbb R^{n\times c}\) is the control factor. We seek a symmetric stabilizing solution \(X\in\mathbb R^{n\times n}\), for which the eigenvalues of the closed-loop matrix \(A^T-CC^TX\) lie in the open left half-plane. 

Schur-based direct methods are practical for small Sylvester and Riccati equations \cite{BartelsStewart,GolubNashVanLoan,Laub}. For large sparse problems with low-rank forcing, two established approaches are alternating direction implicit (ADI) iteration and rational Krylov projection. Early work on large Lyapunov equations includes Penzl's cyclic low-rank Smith method \cite{PenzlLowRankSmith} and the adaptive rational Krylov method of Druskin and Simoncini \cite{DruskinSimonciniAdaptive}. For Sylvester equations, Benner, Li, and Truhar developed a factored ADI iteration \cite{BennerLiTruharADI}, while Casulli and Robol \cite{CasulliRobolSylvester} and Nie and Dai \cite{NieDaiBRA} developed block rational Krylov solvers with adaptive pole selection. For CARE, RADI updates a low-rank solution factor directly \cite{RADI}, while block rational Krylov projection solves a smaller Riccati equation on a space generated from the forcing factor \cite{SimonciniCARE}. For further background on numerical methods, see \cite{SimonciniReview} for linear matrix equations and \cite{BennerSaakSurvey} for large sparse Lyapunov and Riccati equations. A broader overview of matrix equations in dynamical systems and control is given in \cite{MatrixEquationsControlReview}.

The storage cost of block rational Krylov projection depends on how quickly the trial spaces grow. For Sylvester equations, the left and right spaces start from the columns of \(F\) and \(G\), respectively. For CARE, a single space starts from the columns of \(F\). Each full-block step can add up to \(r\) vectors per space. When \(r\) is large and most new directions remain linearly independent, the number of stored vectors grows rapidly. Yet some forcing directions can be well resolved before others. Tangential expansion uses singular-value-based selected linear combinations of the forcing columns to refine the approximation and can reach comparable accuracy in a substantially smaller space \cite[p.~411]{SimonciniReview}. Druskin, Simoncini, and Zaslavsky illustrate this effect for Lyapunov equations \cite{DruskinSimonciniZaslavsky}.

For difficult problems, even a tangential method can require a large trial space. In a classical implementation with a Euclidean orthonormal basis, each new block is orthogonalized against all previously stored basis vectors. Thus each update becomes more expensive as the basis grows, and orthogonalization can dominate the computation when shifted linear solves are relatively inexpensive. We use sketching to identify which old basis vectors to use in the update. The method estimates projection coefficients from short sketches and updates the long candidate vectors using only the selected columns. This reduces the cost of building a large basis and can shorten the solve when basis construction accounts for a substantial share of the runtime.

Sketching has been used to accelerate Gram--Schmidt and projection for linear systems, eigenvalue problems, and matrix functions \cite{BalabanovGrigori,NakatsukasaTropp,CortinovisKressnerNakatsukasa}. For Sylvester equations, Palitta, Schweitzer, and Simoncini combine sketched projection with truncated polynomial Krylov spaces \cite{PalittaSchweitzerSimoncini}. Their recurrence supports a second pass to recover the solution factors with lower storage. We build on the selective basis construction developed in our earlier work on sketched tangential rational Krylov methods for Lyapunov equations \cite{ZhangXueLyap}. The Sylvester extension uses two trial spaces, each with its own shifts and expansion directions. The CARE extension uses one trial space and retains the Euclidean inner products in the quadratic control term. A summary of our contributions in this study is as follows.\vspace{0.05in}

\begin{itemize}
\item For Sylvester equations, we develop a two-sided sketched tangential method with separate shifts and expansion directions on each side. A finite-step error identity separates the effects of the rational filters and the omitted directions. A separate energy bound also accounts for sketching the projection when the coefficients are symmetric and the Sylvester operator is positive definite.
\item For CARE, we develop a sketched projection that retains the Euclidean inner products in the quadratic term. A half-residual identity motivates shifts based on the projected closed loop. We also give a full-order stability test and a local forward-error bound.
\item Both solvers use inexpensive residual estimates. We provide implementations and reproducibility scripts, and compare the methods with full-basis tangential solvers and, for Sylvester equations, full-block rational Arnoldi. Timings by phase and independent residual checks show when cheaper basis updates reduce the overall solve time.
\end{itemize}
\vspace{0.05in}

The remainder of the paper is organized as follows. \Cref{sec:projection} begins with a two-by-two residual calculation. \Cref{sec:algorithm} builds on it to choose expansion directions, update the basis, and decide when to stop. \Cref{sec:error} develops the error estimates and \cref{sec:numerics} examines their numerical implications and the costs of the methods. The conclusion is drawn in \cref{sec:conc}.

\section{From a reduced equation to its residual}\label{sec:projection}
Write $\norm{\cdot}_2$ for the Euclidean vector or induced matrix norm, and $\norm{\cdot}_F$ for the Frobenius norm. Let $U$ and $W$ be trial bases containing the columns of $F$ and $G$, respectively. Their column counts can differ. A left inverse takes a vector in the space back to its basis coordinates. We write $U^\dagger_{\mathrm L}$ and $W^\dagger_{\mathrm L}$ for the chosen left inverses, so $U^\dagger_{\mathrm L}U=I$ and $W^\dagger_{\mathrm L}W=I$. An unsubscripted dagger denotes the Moore--Penrose pseudoinverse. Set
\begin{equation}\label{eq:side}
\begin{aligned}
 H&=U^\dagger_{\mathrm L} AU,& f&=U^\dagger_{\mathrm L} F,& E&=AU-UH,\\
 J&=W^\dagger_{\mathrm L} BW,& g&=W^\dagger_{\mathrm L} G,& K&=BW-WJ.
\end{aligned}
\end{equation}
The projector $UU^\dagger_{\mathrm L}$ splits $AU$ into the projected part $UH$ and the remaining part $E$. Thus $H$ contains the coordinates of the projected action in the basis $U$. Similarly, $WW^\dagger_{\mathrm L}$ splits $BW$ into $WJ$ and $K$. In particular, $U^\dagger_{\mathrm L} E=0$, $W^\dagger_{\mathrm L} K=0$, $F=Uf$, and $G=Wg$. Galerkin projection with orthonormal bases uses $U^\dagger_{\mathrm L}=U^T$ and $W^\dagger_{\mathrm L}=W^T$.

\subsection{A two-by-two Sylvester example}\label{sec:toy}
Take the Sylvester equation \(AX+XB^T+e_1e_1^T=0\), where
\[
 A=-\begin{bmatrix}2&1\\1&3\end{bmatrix},\qquad
 B=-\begin{bmatrix}3&2\\2&5\end{bmatrix},
\]
and \(e_1,e_2\) are the coordinate vectors in \(\mathbb R^2\). Thus \(F=G=e_1\). Choose \(U=W=e_1\), so both trial spaces are one-dimensional. The approximation \(X_y=UyW^T=y e_1e_1^T\) has a single unknown, the scalar \(y\). Substituting it into the original equation gives the residual
\[
 R(y)=AX_y+X_yB^T+e_1e_1^T
     =\begin{bmatrix}
        1-2y-3y & -2y\\
        -y      & 0
      \end{bmatrix}.
\]
The reduced Galerkin equation is \(U^TR(y)W=0\). Here multiplication by \(e_1^T\) on the left and \(e_1\) on the right picks out the upper-left entry. Thus the reduced equation is \(1-2y-3y=0\), which gives \(y=1/5\).

The two off-diagonal entries remain. Indeed, \(Ae_1=-2e_1-e_2\) and \(Be_1=-3e_1-2e_2\). The components along \(e_1\) enter the reduced equation, while the components along \(e_2\) are the defects \(E=-e_2\) and \(K=-2e_2\). At \(y=1/5\), these defects contribute \(-1/5\) to the lower-left entry and \(-2/5\) to the upper-right entry, giving \(\|R(1/5)\|_F^2=1/5\). In larger trial spaces, the same calculation gives residual blocks in place of these entries. The next subsection shows how to compute the residual norm from the two projection defects without forming the full residual matrix.

\subsection{Two defects for Sylvester}\label{sec:sylproj}
For an arbitrary reduced coefficient matrix $Y$, put $X_Y=UYW^T$ and
$T_{\rm S}=HY+YJ^T+fg^T$. Substitution into \eqref{eq:syl} gives
\begin{equation}\label{eq:syl-res}
 R_{\rm S}(X_Y)=UT_{\rm S}W^T+EYW^T+UYK^T.
\end{equation}
The projected equation sets $T_{\rm S}=0$. We keep $T_{\rm S}$ in the residual calculation to account for an inexact reduced solve. If $U,W$ are orthonormal and the projections are Galerkin, complete them with orthonormal complements $U_\perp,W_\perp$. In the completed orthonormal bases the residual has the block form
\[
\begin{bmatrix}
 T_{\rm S} & Y (W_\perp^TK)^T\\
 (U_\perp^TE)Y & 0
\end{bmatrix}.
\]
The upper-left block and the two off-diagonal blocks are independent contributions to the squared norm. It follows that
\begin{equation}\label{eq:syl-norm}
 \norm{R_{\rm S}(X_Y)}_F^2=\norm{T_{\rm S}}_F^2+\norm{EY}_F^2+\norm{KY^T}_F^2 .
\end{equation}
A thin factorization of each defect suffices to evaluate the last two norms. The large residual matrix is never needed.

\subsection{One defect and its transpose for CARE}\label{sec:careproj}
Use the left trial basis alone. In addition to $H,f,E$ from \eqref{eq:side}, let $C_r=U^TC$. For a symmetric reduced coefficient matrix $Y$, put
\[
 T_{\rm C}=HY+YH^T-(YC_r)(YC_r)^T+ff^T,\qquad X_Y=UYU^T .
\]
The linear term uses the left inverse $U^\dagger_{\mathrm L}$ in $H=U^\dagger_{\mathrm L} AU$. The quadratic term uses the physical inner product $C_r=U^TC$. Indeed $X_YC=UYC_r$, even when $U$ is not Euclidean orthonormal. Substitution into \eqref{eq:care} gives
\begin{equation}\label{eq:care-res}
 R_{\rm C}(X_Y)=UT_{\rm C}U^T+EYU^T+UYE^T .
\end{equation}
For Euclidean Galerkin projection with an orthonormal basis \(U\), we have \(U^TE=0\). Complete \(U\) to an orthogonal matrix \([U,U_\perp]\), so that \eqref{eq:care-res} becomes
\[
 [U,U_\perp]^T R_{\rm C}(X_Y)[U,U_\perp]
 =
 \begin{bmatrix}
 T_{\rm C} & (U_\perp^TEY)^T\\
 U_\perp^TEY & 0
 \end{bmatrix}.
\]
The two off-diagonal blocks each have Frobenius norm \(\norm{EY}_F\), so
\begin{equation}\label{eq:care-norm}
  \norm{R_{\rm C}(X_Y)}_F^2=\norm{T_{\rm C}}_F^2+2\norm{EY}_F^2.
\end{equation}

\subsection{Residuals in sketch space}\label{sec:sketch}
For Sylvester, let $S_L\in\mathbb R^{\ell_L\times n}$ and $S_R\in\mathbb R^{\ell_R\times p}$ be independent sketches for the left and right trial spaces. For CARE, use a single sketch $S\in\mathbb R^{\ell\times n}$. To describe the normalization on the $A$ side of either equation, let $V$ be the stored basis and write $\mathsf S$ for its sketch ($S_L$ in Sylvester and $S$ in CARE). If $\mathsf S V$ has full column rank, write its thin QR factorization as $\mathsf S V=Q_V K_V$, with $K_V$ upper triangular, and define $U=V K_V^{-1}$. The algorithm stores $V$ and uses $U$ as a basis for projection onto the same trial space. The sketched matrix $\mathsf S U=Q_V$ has orthonormal columns. The sketch-induced left inverse of $U$ is $U^\dagger_{\mathrm L}=(\mathsf S U)^\dagger\mathsf S=Q_V^T\mathsf S$, so $U^\dagger_{\mathrm L}U=I$ and $Q_V^T\mathsf S E=0$. To compute $Uz$, solve $K_V x=z$ and form $Vx$. Apply the same normalization on the right Sylvester side so that $S_RW$ has orthonormal columns and $W^\dagger_{\mathrm L}=(S_RW)^\dagger S_R$.

Under the subspace embedding assumption that for any $v \in \mathrm{range}(V)$, 
\[
(1-\varepsilon)\|v\|_2^2
\;\le\;
\|\mathsf S v\|_2^2
\;\le\;
(1+\varepsilon)\|v\|_2^2, \quad 
\]
$\norm{\mathsf S Uz}_2=\norm z_2$ leads to $\kappa_2(U)\le\sqrt{\frac{1+\varepsilon}{1-\varepsilon}}$ for the normalized basis $U$. Finite-precision updates and the triangular change of coordinates can still be sensitive when the stored basis $V$ is ill-conditioned. In the experiments we measure the conditioning of $V$ and use an independent residual calculation to assess the attainable accuracy.

Apply the left and right sketches to \eqref{eq:syl-res}. In sketch space, $S_LU$ and $S_RW$ have orthonormal columns, and the sketched defects lie in their orthogonal complements. Thus \eqref{eq:syl-norm}, with $E$ and $K$ replaced by $S_LE$ and $S_RK$, gives $\norm{S_L R_{\rm S}(X_Y) S_R^T}_F^2$. For CARE, use $S$ on both sides of \eqref{eq:care-res}. Formula \eqref{eq:care-norm} then gives $\norm{S R_{\rm C}(X_Y) S^T}_F^2$ with $SE$ in place of $E$. For a precise link to the original norm, suppose both $S_L$ and $S_R$ satisfy the subspace embedding assumption with the same $\varepsilon \in (0,1)$, on the column and row spaces of a given residual $R$, respectively. Then
\begin{equation}\label{eq:embed-res}
  (1-\varepsilon)\norm{R}_F\leq
  \norm{S_L R S_R^T}_F\leq (1+\varepsilon)\norm{R}_F .
\end{equation}
To see this, apply the vector bounds first to the columns of $R$ and then to the rows of $S_LR$. The latter rows remain in the row space of $R$. For the symmetric CARE residual, the same bound holds with $S$ on both sides when it embeds the common column and row space. For example, the factor $0.8$ is sufficient if the squared-norm distortion $\varepsilon$ on each required space is at most $0.2$. With zero reduced residual, the Sylvester residual has rank at most $\operatorname{rank}(E)+\operatorname{rank}(K)$, and the CARE residual has rank at most $2\operatorname{rank}(E)$. These low-dimensional spaces may contain directions from the trial bases as well as the defects. They depend on the sketches through the expansion history and through $Y$. We treat $0.8$ as an empirical margin and compare the two residuals independently in \cref{sec:depth-tests,sec:accuracy}.
\section{Building the trial spaces}\label{sec:algorithm}
We first describe how to expand the trial space associated with \(A\) and \(F\) by one tangential rational Krylov step. As in \cref{sec:sketch}, $\mathsf S$ denotes the sketch on the side being expanded. For the right Sylvester side, use $B$ and $G$ in place of $A$ and $F$, with $\mathsf S=S_R$. CARE uses only one trial space.

\subsection{Selecting a useful block}\label{sec:targets}
For a test shift $s$, assume $sI-A$ and $sI-H$ are invertible. The current trial-space approximation to $(sI-A)^{-1}F$ is $U(sI-H)^{-1}f$, where $f=U^\dagger_{\mathrm L}F$. The corresponding residual is
\begin{equation}\label{eq:target-res}
 F-(sI-A)U(sI-H)^{-1}f=E(sI-H)^{-1}f,
\end{equation}
where $E=AU-UH$. The same defect \(E\) appearing in the matrix equation residual also appears in the shifted-system residual \(E(sI-H)^{-1}f\). For a unit vector \(\gamma\in\mathbb R^r\), consider the shifted system \((sI-A)u=F\gamma\). Its projected approximation is \(u_\gamma=U(sI-H)^{-1}f\gamma\), with residual \(F\gamma-(sI-A)u_\gamma=E(sI-H)^{-1}f\gamma\). Take the leading $q$ right singular vectors $\Gamma$ of the residual in \eqref{eq:target-res}, measured either in the original space or in sketch space. The $r\times q$ matrix $\Gamma$ selects $q$ combinations of forcing columns. If $q=r$ all directions are retained. Put $\Phi_s=(sI-H)^{-1}f\Gamma$.

The test shift $s$ determines the tangential directions $\Gamma$. For the shifted solve, we may choose a shift $\tau$ whose factorization is already available. To see how the directions selected at $s$ can be used at $\tau$, observe that
\begin{equation}\label{eq:continuations}
 (\tau I-A)^{-1}U(\tau I-H)\Phi_s
     = U\Phi_s + (\tau I-A)^{-1}E\Phi_s .
\end{equation}
For fixed $s,\tau,\Gamma$, the exact solution blocks obtained with right-hand sides $U(\tau I-H)\Phi_s$ and $E\Phi_s$ differ by $U\Phi_s$, which lies in the current trial space. Appending either block therefore gives the same enlarged space. Our Sylvester solver implementation uses $U(\tau I-H)\Phi_s$; when $\tau=s$, this right-hand side equals $F\Gamma$ and can be formed directly from $F$. Our CARE solver implementation uses $E\Phi_s$, formed from the thin defect representation described below.

With exact shifted solves, all columns of the defect \(E\) can be represented using a block with at most \(r\) columns. To see why, write \(\mathcal U=\range(U)\). We claim that \(A\mathcal U\subseteq\mathcal U+\range(AF)\) at every step. This holds initially because \(\mathcal U=\range(F)\). Suppose it holds for the current space. The right-hand side \(U(\tau I-H)\Phi_s\) has columns in \(\mathcal U\), and \(E\Phi_s=(AU-UH)\Phi_s\) has columns in \(\mathcal U+\range(AF)\) by the induction hypothesis. For either right-hand side \(D\), the exact solution of \((\tau I-A)Z=D\) satisfies \(AZ=\tau Z-D\). Thus, for the enlarged space \(\mathcal U_+=\mathcal U+\range(Z)\), both \(A\mathcal U\) and \(\range(AZ)\) lie in \(\mathcal U_++\range(AF)\). This proves the claim.

Now let \(P=UU^\dagger_{\mathrm L}\). Since \(I-P\) annihilates the current basis, the claim gives \(E=(I-P)AU=(I-P)AFD_0\) for some coefficient matrix \(D_0\). The block \((I-P)AF\) has only \(r\) columns, regardless of the current basis dimension. Its thin QR factorization gives \(E=QC_E\), where \(Q\) has orthonormal columns and \(C_E\) has at most \(r\) rows. We can therefore select directions from the right singular vectors of \(C_E(sI-H)^{-1}f\) and evaluate the stopping term as \(\norm{EY}_F=\norm{C_EY}_F\). For the sketched tests, we apply the same argument to \(\mathsf S E\), factoring \(\mathsf S(I-P)AF\).

\paragraph{What one expansion captures}
When $s$ and $\tau$ differ, the directions are chosen using one shifted
system and applied through another. The following bound separates the two
effects for a single expansion.

\begin{proposition}[Direction and shift effects]\label{prop:shift-direction}
For real shifts $s,\tau$, let $\mathcal R_x=E(xI-H)^{-1}f$ for $x=s,\tau$, and suppose the shifted systems
in \eqref{eq:target-res} are nonsingular at these shifts. Let
$P=\Gamma\Gamma^T$, with $\Gamma^T\Gamma=I$, and let $\Pi_+$ be the
Euclidean orthogonal projector onto the expanded space from
\eqref{eq:continuations}. Then
\begin{eqnarray}\label{eq:shift-direction-bound}
 &&\norm{(I-\Pi_+)(\tau I-A)^{-1}F}_F
\\ \nonumber
&\leq& \norm{(\tau I-A)^{-1}}_2
  \bigl(\norm{\mathcal R_\tau(I-P)}_F^2+
            \norm{(\mathcal R_\tau-\mathcal R_s)P}_F^2\bigr)^{1/2}.
\end{eqnarray}
\end{proposition}
\begin{proof}
Equation \eqref{eq:target-res} at $\tau$ gives
$(\tau I-A)^{-1}F=U(\tau I-H)^{-1}f+(\tau I-A)^{-1}\mathcal R_\tau$.
The first term lies in the old space. By \eqref{eq:continuations},
the range of $(\tau I-A)^{-1}\mathcal R_sP$ lies in the expanded space. Hence
the left-hand side is the norm of the projection of
$(\tau I-A)^{-1}(\mathcal R_\tau-\mathcal R_sP)$ onto the orthogonal complement.
The two terms in
$\mathcal R_\tau-\mathcal R_sP=\mathcal R_\tau(I-P)+(\mathcal R_\tau-\mathcal R_s)P$ are Frobenius-orthogonal
since their right factors project onto complementary spaces.
Taking norms gives \eqref{eq:shift-direction-bound}.
\end{proof}

The first term measures what is lost by keeping only $q$ directions at the solve shift. The second term measures what changes on those directions when we select them at $s$ and solve at $\tau$. The resolvent identity gives
$\mathcal R_\tau-\mathcal R_s=(s-\tau)E(\tau I-H)^{-1}(sI-H)^{-1}f$.
Thus the mismatch depends on the shift difference and on the two reduced
shifted solves. With $s=\tau$, choosing the leading right singular vectors of
$\mathcal R_s$ minimizes the Frobenius tail in \eqref{eq:shift-direction-bound}
among rank-$q$ projectors. For the sketched rule, the same statement applies
to the sketched tail. If $\mathsf S$ preserves squared norms within
$1\pm\varepsilon$ on the realized range of $E$, the physical bound follows
from the two sketched terms with an extra factor $(1-\varepsilon)^{-1/2}$.
Both sketched terms can be evaluated using the same thin factor of $\mathsf S E$ and one
additional reduced shifted solve at $\tau$.

\paragraph{What changes with inexact solves}
An inexact shifted solve can add defect directions outside the thin space generated by the projected $AF$ block. The direction scores and the compact stopping estimate can miss these directions, which is one reason to verify the returned factors independently.
Let $B_j$ be the intended right-hand side of expansion $j$ and let
$G_j=B_j-(\tau_j I-A)Z_j$ be the residual of the computed block. Then
$AZ_j=\tau_j Z_j-B_j+G_j$. To isolate the effect of the solves, keep the other
operations exact and write the current basis as
$U=F C_F+[Z_1,\ldots,Z_k]C_Z$.
The CARE implementation uses the thin representation to form $B_j$ as a combination of the projected $AF$ columns. Thus the intended right-hand sides for both equations lie in the span of the current basis and $AF$. Applying
$I-UU^\dagger_{\mathrm L}$ to $AU$ therefore gives
\[
 E=(I-UU^\dagger_{\mathrm L} )AF C_{AF}+(I-UU^\dagger_{\mathrm L} )[G_1,\ldots,G_k]C_Z,
\]
where $C_{AF}$ collects the coefficients of $AF$ from the initial block and
the right-hand sides. The first term lies in the thin projected $AF$
space. The second can add directions outside it. On the left of the Sylvester equation, the missing
part of the defect is multiplied by $Y$ and $W^T$ in \eqref{eq:syl-res}.
Even small individual solve residuals can accumulate and be amplified by
$C_Z$. Forming the right-hand sides, updating the basis, and computing the
projection can introduce further rounding errors. The independent terminal
check in \cref{sec:workflow} evaluates the residual of the returned factors
from full-space matrix actions.

For the one-step estimate, let $G_{\rm lin}$ be the right-hand side minus the
computed shifted action for the selected directions. In the proof of \cref{prop:shift-direction}, subtracting the computed block
changes $\mathcal R_\tau-\mathcal R_sP$ to $\mathcal R_\tau-\mathcal R_sP+G_{\rm lin}\Gamma^T$. This adds at most
$\norm{(\tau I-A)^{-1}}_2\norm{G_{\rm lin}}_F$ to the bound. The estimate concerns the
coverage of one shifted solution block. The full Sylvester error also
depends on the two accumulated filters and direction terms studied in
\cref{sec:error}.

\subsection{One selective orthogonalization update}\label{sec:select}
Suppose the shifted solve has produced a candidate block $Z$ of width $q$. The current basis has $m$ columns, with thin sketch factorization $\mathsf S V=Q_V K_V$. One SGS1 update proceeds as follows.
\begin{enumerate}
\item Apply $\mathsf S$ to the candidate and solve $K_VD=Q_V^T\mathsf S Z$. Row $i$ of $D$ gives the coefficients of the $i$th stored vector across all candidate columns.
\item Let $\mathcal J$ index the $d$ largest row norms of $D$. Subtract the contributions of those vectors,
\begin{equation}\label{eq:select}
       Z_{\rm new}=Z-V(:,\mathcal J)D(\mathcal J,:).
\end{equation}
All columns use the same set $\mathcal J$, so the subtraction is a single block matrix multiplication.
\item Check that the new sketched block adds independent directions. Normalize the block in sketch space and extend the thin QR using the new columns.
\end{enumerate}
The subtraction leaves the enlarged trial space unchanged. So does normalization when it is nonsingular. The stored basis $V$ can be oblique. The normalization $U=VK_V^{-1}$ gives orthonormal columns in $\mathsf S U$.

In the experiments, each sketch has $\ell=5m_{\max}$ rows, with $m_{\max}$ the dimension budget. The sketch is much shorter than the original vectors when the dimension budget is small relative to their length. In each column, eight distinct rows are chosen uniformly and assigned independent signs with magnitude $1/\sqrt{8}$. If one side is small, we can use a basis for the entire smaller side as in \cref{sec:small-side}. The main comparisons set $d=\min\{m,\lfloor m_{\max}/4\rfloor\}$. \Cref{sec:depth-tests} also tests increasing $d$ when the updated sketch block makes a small angle with the old space.

Both classical methods apply MGS against the whole basis and finish with a block QR. CMGS repeats its pass if the smallest post-pass to pre-pass norm ratio over block combinations is at most $1/2$, or if the small Gram test used to compute that ratio fails. Their residual calculations use \eqref{eq:syl-norm} and \eqref{eq:care-norm} in original coordinates.\smallskip

\begin{center}
\small
\begin{tabular}{@{}lll@{}}
\hline
 & MGS2 and CMGS & SGS1 \\
\hline
Projection coefficients & All $m$ long columns & All $m$ sketched columns \\
Long-vector updates & Order $nmq$ per pass & Order $ndq$ \\
Orthogonality & Euclidean & $\mathsf S U$ Euclidean orthonormal \\
\hline
\end{tabular}
\end{center}
\smallskip

The SGS1 inner products cost order $\ell mq$ and are followed by a triangular solve. The costs of sketching, extending the QR, and gathering the selected columns also enter the basis timing. The saving in long-vector arithmetic is largest when $d$ is much smaller than $m$.

\subsection{Putting the steps together}\label{sec:workflow}
\Cref{alg:solve} lists the shared iteration. With two projected operators, the Sylvester method solves $HY+YJ^T+fg^T=0$. The two sides have their own test shifts, solve shifts, and block directions. If one side is small, it can be retained exactly as described below.

With one projected operator, CARE solves the reduced equation $T_{\rm C}=0$ of \cref{sec:careproj} for a symmetric stabilizing coefficient $Y$. We use a warm-started reduced Newton method with a dense fallback. The fallback attempts to solve the same projected equation. A sketch that preserves norms on the trial space can still change the projected dynamics enough to prevent a stabilizing reduced solution, as the supplement illustrates. In the adaptive CARE runs, a small menu is updated using the slowest decay rates of the projected open- and closed-loop matrices, as described in the supplement. The matrix used in the large shifted systems remains $A$.

\begin{algorithm}[t]
\caption{Tangential rational projection with a sketched or orthonormal basis}
\label{alg:solve}
\begin{enumerate}
\item Initialize each active side with the corresponding forcing block. In the sketched variant, draw the sketch and initialize the QR of the sketched basis.
\item At a residual checkpoint, solve the reduced equation. Report failure if the reduced Sylvester solve fails or the CARE solver returns no acceptable stabilizing solution. Otherwise evaluate \eqref{eq:syl-norm} or \eqref{eq:care-norm} in the chosen coordinates. End the iteration when the stopping test passes or the dimension budget is exhausted.
\item On each active side, choose $s,\tau$ and the tangential directions. Solve the shifted block system and check its relative residual. Report failure if this check fails.
\item Orthogonalize and normalize the new block. If the numerical rank test rejects the block, report failure. Otherwise update the projected quantities and return to step 2. Store the approximation through its basis factors and $Y$.
\end{enumerate}
\end{algorithm}

We divide each stopping norm by $\norm{FG^T}_F$ or $\norm{FF^T}_F$, evaluated from small Gram matrices. For example, $\norm{FG^T}_F^2=\operatorname{tr}((F^TF)(G^TG))$. In the large generated comparisons, the classical methods use the requested tolerance and SGS1 uses $0.8$ times that tolerance in sketch coordinates.

The stopping test selects a candidate for terminal validation. After iteration ends, we independently check the original-space residual against the requested tolerance. For CARE we also report whether the full-order closed loop is certified stable. The residual and stability outcomes are separate. Failure of the stability test leaves stability uncertified. These checks are timed separately, and a missed residual target is recorded at termination. For Chipcool1, an original-coordinate residual audit is part of the stopping test and is included in the solve time (see \cref{sec:chipcool}).

\subsection{Keeping a small Sylvester side exact}\label{sec:small-side}
Suppose $p$ is small enough for dense operations on $B$. Take a real Schur decomposition $B=Q T_BQ^T$, with $Q$ orthogonal, and set $\widetilde G=Q^TG$. The shifted modes of $B$ are then all available in the small matrix $T_B$. Set $W=Q$ and $W^\dagger_{\mathrm L}=Q^T$ in \eqref{eq:side}. This makes $J=T_B$ and $K=0$. Only the left space is expanded, and the reduced equation is
\[
 HY+YT_B^T+f\widetilde G^T=0.
\]
The approximation remains $UYQ^T$. For a diagonal $T_B$, the corresponding full equation consists of one shifted system per right-side eigenvalue, since the $j$th column of $XQ$ solves $(A+(T_B)_{jj}I)(XQ)_{:j}=-F(\widetilde G^T)_{:j}$. The projected method uses one left space across these right-side modes. The real Schur form also accommodates the two-by-two blocks for conjugate eigenvalues. The computational choice depends on the cost of the distinct shifted systems and on the left dimension required to capture their actions.

For a sketched left basis and an exact right basis, the stopping calculation is just
\begin{equation}\label{eq:one-side-sketch}
 \norm{S_L R_{\rm S}(X_Y)}_F^2=\norm{T_{\rm S}}_F^2+\norm{S_LEY}_F^2,
 \qquad T_{\rm S}=HY+YT_B^T+f\widetilde G^T .
\end{equation}
It follows from \eqref{eq:syl-res} because $Q$ is orthogonal and $S_LU$ has orthonormal columns orthogonal to the columns of $S_LE$. If $S_L$ preserves squared column norms within $1\pm\varepsilon$ on the residual range, then the lower factor in \eqref{eq:embed-res} is replaced by $\sqrt{1-\varepsilon}$. There is one norm distortion rather than a product of two. In the analysis of \cref{sec:sylerr}, retaining the right side exactly also sets all its directional differences to zero.
\section{What the poles and directions control}\label{sec:error}
The residual formulas in \cref{sec:projection} drive the stopping tests. To understand the Sylvester forward error, start with \cref{thm:syl-error}, which identifies the filter and direction terms. Bound \eqref{eq:cancellation-bound} retains cancellation between the filter terms and can be used as a diagnostic with extra thin shifted solves. Complete blocks give the pole-dependent bound \eqref{eq:exp-bound}. For symmetric coefficients with a positive definite Sylvester operator, \cref{thm:syl-energy} separates the effect of choosing the spaces from that of sketching the projection on those spaces.

For CARE, \eqref{eq:care-mixed} explains the use of projected closed-loop information in shift selection. The separate test \eqref{eq:stability} uses the original-space residual to check full-order stability under dissipativity.

\subsection{A two-sided identity for Sylvester}\label{sec:sylerr}
Throughout the Sylvester analysis write $M=-A$, $N=-B$, so that $MX+XN^T=FG^T$. Let $H_M=U^\dagger_{\mathrm L} M U$ and $H_N=W^\dagger_{\mathrm L} N W$. The reduced equation reads
$H_M Y+Y H_N^T=fg^T$. We assume that both equations are uniquely solvable and that all shifted inverses below exist on the corresponding full and reduced spaces. A solve with $\tau I-A$ becomes a solve with $M+\tau I$, so its pole on the $M$ side is $-\tau$. Write $-\beta_i$ for the left poles and $-\alpha_i$ for the right poles, $i=1,\ldots,k$. We take equal-length prefixes for the identity. Either trial space may include additional directions. Define
\begin{align*}
 a(z)&=\prod_{i=1}^k\frac{z-\alpha_i}{z+\beta_i},&
 b(w)&=\prod_{i=1}^k\frac{w-\beta_i}{w+\alpha_i},\\
 u_i(z)&=\frac{1}{z+\beta_i}\prod_{j<i}\frac{z-\alpha_j}{z+\beta_j},&
 v_i(w)&=\frac{1}{w+\alpha_i}\prod_{j<i}\frac{w-\beta_j}{w+\alpha_j}.
\end{align*}
Thus each side uses the positive shifts from the opposite side as its filter zeros. The left filter pairs zeros $\alpha_i$ with poles $-\beta_i$, and the right filter pairs zeros $\beta_i$ with poles $-\alpha_i$. Repeated poles are allowed. The following identities are algebraic and remain valid with complex poles and ordinary transposes. The forward diagnostics use pole prefixes closed under conjugation.

It helps to look at just one pair of poles. Subtract the product of its two filter factors from one. Multiplying out the two linear numerators shows that the difference is
$(\alpha_i+\beta_i)(z+w)/[(z+\beta_i)(w+\alpha_i)]$.
For several pairs, the identity $1-\prod_i t_i=\sum_i(1-t_i)\prod_{j<i}t_j$ gives
\begin{equation}\label{eq:kernel}
      1-a(z)b(w)=(z+w)\sum_{i=1}^k c_i u_i(z)v_i(w),
      \qquad c_i=\alpha_i+\beta_i .
\end{equation}
The factor $z+w$ is the scalar version of the Sylvester operator. This observation explains why subtracting a filtered part of the solution leaves a sum of thin products.

\begin{theorem}[Pole and direction contributions]\label{thm:syl-error}
Let $U^\dagger_{\mathrm L} U=W^\dagger_{\mathrm L} W=I$, $F=Uf$, and $G=Wg$. Under the stated solvability conditions, the lifted reduced solution $X_Y=UYW^T$ satisfies
\begin{equation}\label{eq:syl-error}
 X-X_Y=a(M)Xb(N)^T-Ua(H_M)Yb(H_N)^TW^T+\Delta ,
\end{equation}
where
\begin{align}
  P_i &=u_i(M)F, &\widehat P_i&=Uu_i(H_M)f,\nonumber\\
  Q_i &=v_i(N)G, &\widehat Q_i&=Wv_i(H_N)g,\nonumber\\
  \Delta &=\sum_{i=1}^k c_i\bigl((P_i-\widehat P_i)Q_i^T+
                   \widehat P_i(Q_i-\widehat Q_i)^T\bigr).\label{eq:direction}
\end{align}
The unhatted blocks are full-space rational actions; the hatted blocks are reduced actions lifted to the original coordinates. On the left, the complete block space for this prefix is the column span of $[D,MD,\ldots,M^kD]$, where $D=q(M)^{-1}F$ and $q(z)=\prod_{j=1}^k(z+\beta_j)$. The right space is defined analogously using $N,G$ and the right poles. If both trial spaces contain the complete block rational Krylov spaces for the corresponding pole prefixes and forcing blocks, then $\Delta=0$.
\end{theorem}
\begin{proof}
Left multiplication by $M$ and right multiplication by $N^T$ commute as operators on matrices. Evaluate \eqref{eq:kernel} at those operators and apply it to $X$. The factor $z+w$ maps $X$ to $FG^T$. Thus
$X-a(M)Xb(N)^T=\sum_i c_i P_iQ_i^T$.
The same argument for $H_M,H_N$ gives $Y-a(H_M)Yb(H_N)^T$. Lifting it with $U,W$ and subtracting gives \eqref{eq:syl-error} and \eqref{eq:direction}.

For the last statement, consider the complete block space on the left. For $0\le j\le k$ it follows inductively that $M^jD=UH_M^j U^\dagger_{\mathrm L} D$. Applying this relation to $q$ gives $q(H_M)U^\dagger_{\mathrm L} D=f$. Each $u_i$ can be written as $p_i/q$ with $\deg p_i\leq k$. Applying the same relation to $p_i$ proves $P_i=\widehat P_i$. The right space gives $Q_i=\widehat Q_i$ in the same way.
\end{proof}

The first two terms in \eqref{eq:syl-error} describe how the two rational filters act on the original and reduced solutions. The sum $\Delta$ measures how well the trial spaces represent the filtered forcing blocks. In a tangential run, a small pole factor alone does not control this sum. One way to see which directions are missing is to set $\mathcal E_i=P_i-\widehat P_i$. Then
\begin{equation}\label{eq:direction-rec}
 (M+\beta_iI)\mathcal E_i=-\sum_{j<i}c_j\mathcal E_j-(MU-UH_M)u_i(H_M)f.
\end{equation}
This follows by writing $(M+\beta_iI)P_i=F-\sum_{j<i}c_jP_j$ and subtracting its lifted reduced counterpart. The right side has the analogous recursion. Each step involves a thin block. The nonnormal comparison in \cref{sec:controlled-poles} measures both contributions at matched solve budgets. The first two terms of \eqref{eq:syl-error} are measured together because they can nearly cancel.

\subsection{What the finite identity can bound}\label{sec:syl-bounds}
Define the Sylvester separation $\operatorname{sep}(M,-N^T)$ as the minimum of
$\norm{MZ+ZN^T}_F$ over $\norm Z_F=1$, and let $s_*>0$ be a known lower bound. For example, if $\sym(M)\succeq\gamma_M I$, $\sym(N)\succeq\gamma_N I$, and $\gamma_M+\gamma_N>0$, then $s_*=\gamma_M+\gamma_N$ works. This follows by taking the Frobenius inner product of $MZ+ZN^T$ with $Z$ and applying Cauchy--Schwarz. Here $\sym(D)=(D+D^T)/2$ for a real matrix $D$.

By \eqref{eq:syl-error}, the forward error is bounded by
\begin{equation}\label{eq:full-bound}
 \norm{a(M)}_2\norm{b(N)}_2\frac{\norm{FG^T}_F}{s_*}
 +\norm{Ua(H_M)Yb(H_N)^TW^T}_F+\norm{\Delta}_F.
\end{equation}
For normal $M,N$, the product of the first two norms in \eqref{eq:full-bound} is
\[
 \max_{z\in\sigma(M)}|a(z)|\max_{w\in\sigma(N)}|b(w)|.
\]
Since $b(w)=1/a(-w)$ as a rational identity, this is a rational separation quantity for $\sigma(M)$ and $-\sigma(N)$ \cite{Beckermann,MasseiRobol}. For a nonnormal coefficient a contour resolvent bound can replace the spectral maximum, as discussed below. How the sketch can change the reduced resolvent is described in the supplement.

The directions contribute through thin products. Let $d_i=\norm{P_i-\widehat P_i}_F$, $e_i=\norm{Q_i-\widehat Q_i}_F$, and let $\rho_i$ bound $\norm{(M+\beta_i I)^{-1}}_2$. From \eqref{eq:direction-rec},
\begin{equation}\label{eq:direction-bound}
 d_i\le \rho_i\left(\sum_{j<i}|c_j|d_j+
           \norm{(MU-UH_M)u_i(H_M)f}_F\right).
\end{equation}
The same recursion on the right bounds $e_i$. Taking norms of the thin products gives
\[
 \norm{\Delta}_F\le\sum_i|c_i|
    \bigl(d_i\norm{Q_i}_F+\norm{\widehat P_i}_F e_i\bigr).
\]
Here $\norm{Q_i}_F$ can be bounded from earlier terms using $(N+\alpha_i I)Q_i=G-\sum_{j<i}c_jQ_j$. Alternatively, a diagnostic can compute $Q_i$ directly by thin shifted solves. The recursion shows how the omitted components of the projected matrix action enter and how the shifted inverses amplify them. In the complete block case, exactness makes the two direction differences zero. If one side is retained in full, its direction differences alone are zero.

\paragraph{Keeping cancellation between the filter terms}
The two filtered solutions in \eqref{eq:syl-error} can be close even when each has a large norm. Define
\[
 \begin{aligned}
 F_a&=a(M)F,& G_b&=b(N)G,\quad &Y_f=a(H_M)Yb(H_N)^T,\\
 f_a&=a(H_M)f,& g_b&=b(H_N)g.&&
 \end{aligned}
\]
Commutation with the corresponding matrices gives $H_MY_f+Y_fH_N^T=f_ag_b^T$. With $E_M=MU-UH_M$ and $E_N=NW-WH_N$, form the thin-product sum
\begin{equation}\label{eq:filtered-residual}
 R_f=(F_a-Uf_a)G_b^T+Uf_a(G_b-Wg_b)^T
      -E_MY_fW^T-UY_fE_N^T .
\end{equation}
This is $F_aG_b^T-(MUY_fW^T+UY_fW^TN^T)$, the residual of the filtered lifted approximation. It is also the Sylvester operator applied to the difference of the two filter terms in \eqref{eq:syl-error}. Hence
\begin{equation}\label{eq:cancellation-bound}
 \norm{X-X_Y}_F\le \frac{\norm{R_f}_F}{s_*}+\norm{\Delta}_F .
\end{equation}
Taking the norm of the sum in \eqref{eq:filtered-residual} preserves cancellation. It can be done by factoring the concatenated left and right thin blocks and taking the Frobenius norm of the resulting small product. Complete block exactness gives $F_a=Uf_a$ and $G_b=Wg_b$, so then only the two matrix-action defects enter \eqref{eq:filtered-residual}. Computing $F_a,G_b$ and the direction terms explicitly can entail extra shifted solves. We use these quantities to understand the error contributions, and use the cheaper formulas of \cref{sec:projection} for stopping.

\subsection{A two-sided rational approximation bound for complete blocks}\label{sec:syl-exp}
Here we ask how the poles control the error when both spaces contain the complete blocks. The Lyapunov analysis in \cite{ZhangXueLyap} uses rational exactness to
cancel a finite approximation of the matrix exponential. For Sylvester,
the integral solution contains two exponential actions, one for each
coefficient. The same argument applies to the two actions separately. For
each side choose a contour enclosing its full and reduced spectra in
$\Re z\geq\eta>0$. The interior and boundary must contain no zeros of the
pole denominator $q$.
Choose $k+1$ distinct nodes inside the contour and let $\omega$ be their
monic node polynomial. With $\psi=\omega/q$, define for each full or
reduced coefficient $D$ on that side
\[
 B_D=\frac{|\Gamma|}{2\pi}\max_{z\in\Gamma}\norm{(zI-D)^{-1}}_2,
 \qquad C_D=B_D\max_{z\in\Gamma}|q(z)/\omega(z)|\,\norm{\psi(D)}_2.
\]
For complete block spaces on both sides, the resulting bound is
\begin{equation}\label{eq:exp-bound}
 \norm{X-X_Y}_F\le
 \frac{c_L B_N\norm G_F+\norm U_2 B_{H_M}\norm f_F c_R}{\eta_L+\eta_R},
\end{equation}
where $c_L=C_M\norm F_F+\norm U_2 C_{H_M}\norm f_F$ and
$c_R=C_N\norm G_F+\norm W_2 C_{H_N}\norm g_F$.
The proof is in the supplement. A tangential space can lose interpolant
exactness. For such a space, \cref{thm:syl-error} gives a separate expression
for the directional error. In a nonnormal problem the contour constants
in \eqref{eq:exp-bound} can be quite conservative, as the supplement illustrates.

\subsection{A pole bound that separates the choice of space and its projection}\label{sec:syl-energy}
The directional term in \cref{thm:syl-error} compares the original rational actions with the lifted reduced rational actions. The trial spaces may omit some of the vectors, and the projected rational functions may give different coefficients even in a good trial space. For this energy argument we need a self-adjoint positive definite Sylvester operator. For symmetric $M,N$, this amounts to $\lambda_{\min}(M)+\lambda_{\min}(N)>0$. Taking both coefficients positive definite is one way to satisfy this condition. The finite identity in \cref{thm:syl-error} and the complete-block bound \eqref{eq:exp-bound} have their own hypotheses and also cover nonsymmetric coefficients.

Write $\mathcal L Z=MZ+ZN^T$ and $\norm Z_{\mathcal L}^2=\langle Z,\mathcal L Z\rangle_F$. Let $Q_L,Q_R$ be Euclidean orthonormal bases of the two trial spaces, and let $\Pi_L=Q_LQ_L^T$, $\Pi_R=Q_RQ_R^T$. In the next result both projections use these \emph{same} spaces, possibly obtained by a tangential or selective expansion. Denote the Euclidean Galerkin approximation by $X_o=Q_LY_oQ_R^T$ and the sketched approximation by $X_s=Q_LY_sQ_R^T$. The sketched compressions in the bases $Q_L$ and $Q_R$ are
\[
 H_s=(S_L Q_L)^\dagger S_LMQ_L,\qquad
 J_s=(S_R Q_R)^\dagger S_R NQ_R .
\]
The corresponding Euclidean compressions are $H_o=Q_L^TMQ_L$ and $J_o=Q_R^TNQ_R$. The forcing blocks belong to the spaces, so both projections give the same reduced right-hand side.

Let $Z_k=\sum_{i=1}^k c_i P_iQ_i^T$. By \eqref{eq:kernel},
$X-Z_k=a(M)Xb(N)^T$. This is the $k$-step alternating direction implicit (ADI) approximation for these shifts. Project $Z_k$ into the trial spaces and measure the part left out by
\begin{equation}\label{eq:discarded-adi}
 \mathcal G_k=Z_k-\Pi_LZ_k\Pi_R.
\end{equation}
To compare with \eqref{eq:direction}, write $\widehat Z_k=\sum_i c_i\widehat P_i\widehat Q_i^T$. Then $\Delta=Z_k-\widehat Z_k$ compares the full and lifted reduced actions, whereas $\mathcal G_k$ measures the part of $Z_k$ outside the chosen product space. For example, the left contribution in \eqref{eq:discarded-adi} is obtained by replacing each $P_i$ by $(I-\Pi_L)P_i$ in the thin product. The other contribution uses $\Pi_LP_i$ and $(I-\Pi_R)Q_i$. The term vanishes for complete block spaces. For the first paired step, $P_1,Q_1$ in \eqref{eq:direction} are the shifted solutions with the original forcing blocks. Proposition~\ref{prop:shift-direction} bounds their two omitted components. Later steps involve filtered forcing blocks.

\begin{theorem}[Pole, direction, and compression contributions]\label{thm:syl-energy}
Suppose $M,N$ are symmetric with $\lambda_{\min}(M)+\lambda_{\min}(N)>0$, and the sketches have full column rank on the trial bases. Assume that $M+\beta_i I$ and $N+\alpha_i I$ are invertible for each pole pair. Set
\[
 \theta_k=\max_{z\in\sigma(M)}|a(z)|\,
           \max_{w\in\sigma(N)}|b(w)|,\qquad
 \Lambda_o=\lambda_{\max}(H_o)+\lambda_{\max}(J_o).
\]
Assume the two pole lists are closed under conjugation, so $Z_k$ is real. Then $\norm{X-X_o}_{\mathcal L}\le\theta_k\norm X_{\mathcal L}+\norm{\mathcal G_k}_{\mathcal L}$. Let $\delta H=H_s-H_o$, $\delta J=J_s-J_o$ and let $\widehat s>0$ be a lower bound for the sketched reduced Sylvester separation. A sufficient lower bound when positive is
\begin{equation}\label{eq:energy-sep}
 \widehat s=\lambda_{\min}(H_o)+\lambda_{\min}(J_o)
                  -\norm{\delta H}_2-\norm{\delta J}_2.
\end{equation}
The sketched solution satisfies
\begin{equation}\label{eq:syl-energy}
\begin{split}
 \norm{X-X_s}_{\mathcal L}^2\le {}&
   \bigl(\theta_k\norm{X}_{\mathcal L}+\norm{\mathcal G_k}_{\mathcal L}\bigr)^2\\
 & +\frac{\Lambda_o}{\widehat s^2}\norm{\delta HY_o+Y_o\delta J^T}_F^2 .
\end{split}
\end{equation}
\end{theorem}
\begin{proof}
In eigenvector coordinates for $M,N$, the squared energy is the sum of squared entries weighted by the corresponding sums of eigenvalues. Multiplying each entry of $X$ by the two scalar filter values therefore bounds the filtered energy by $\theta_k\norm X_{\mathcal L}$. The Galerkin error is energy-orthogonal to every matrix with left and right factors in the trial spaces. Compare with the member $\Pi_L Z_k\Pi_R$ of this space to obtain the first bound. The estimate for $\widehat s$ follows by taking a Frobenius inner product of the sketched reduced operator with its argument and bounding the two perturbations by their spectral norms. Subtracting the two reduced equations gives
\[
 H_s(Y_s-Y_o)+(Y_s-Y_o)J_s^T=-\delta HY_o-Y_o\delta J^T .
\]
The energy of $X_s-X_o$ is bounded by $\sqrt{\Lambda_o}\norm{Y_s-Y_o}_F$. Since $X_s-X_o$ lies in the trial space, Galerkin orthogonality gives
$\norm{X-X_s}_{\mathcal L}^2=\norm{X-X_o}_{\mathcal L}^2+\norm{X_s-X_o}_{\mathcal L}^2$.
Combining these estimates proves \eqref{eq:syl-energy}.
\end{proof}

The pole factor in \cref{thm:syl-energy} uses the original spectra alone. With complete blocks it bounds the relative energy error of Euclidean Galerkin. The supplement bounds $\delta H,\delta J$ using the sketches' distortion of the joint spaces containing each basis and its matrix image. These are conditional bounds on the realized spaces. Palitta, Schweitzer, and Simoncini already compare sketch and Arnoldi projections on the same spaces \cite[Sec.~3.1]{PalittaSchweitzerSimoncini}. The energy estimate here uses energy orthogonality to isolate the change in projection from the pole and space terms. The supplement reports the measured projection change and its bound on a small problem whose exact solution is available.

There is also a simple lower bound explaining why pole choice alone can fail. For any $X_Y$ with column space in the left trial space,
\begin{equation}\label{eq:space-lower}
 \norm{X-X_Y}_F\ge\norm{(I-\Pi_L)X}_F .
\end{equation}
If too few directions are selected, the part of $X$ outside the space can remain large even as $\theta_k$ falls. \Cref{sec:controlled-poles} tests this mechanism by fixing the poles and the number of added columns, then changing the rule that selects directions.
\subsection{CARE and a mixed Sylvester equation}\label{sec:careerr}
When the reduced CARE is solved exactly, let
\[
       K_{\rm c}=H-Y C_r C_r^T,\qquad R_{1/2}=EY .
\]
The transpose of $K_{\rm c}$ is the reduced closed-loop matrix. Rearranging the reduced equation gives
\begin{equation}\label{eq:care-mixed}
   AUY+UY K_{\rm c}^T+Ff^T=R_{1/2},\qquad U^\dagger_{\mathrm L} R_{1/2}=0 .
\end{equation}
Thus $UY$ is a projected approximation for a mixed Sylvester equation with the original open-loop matrix on the left and the current reduced closed-loop matrix on the right. The CARE residual is $R_{1/2}U^T+UR_{1/2}^T$. The two summands explain the name half-residual for $R_{1/2}$. They also explain why a formula for $R_{1/2}$ can help interpret shift selection.

In the rank-one complete-space case the supplement extends Simoncini's
rational filter formula to the sketched projection
\cite[Theorem~5.4]{SimonciniCARE}. The high-rank method uses the mixed
equation \eqref{eq:care-mixed}, which holds on the computed tangential space
and motivates the projected closed-loop shift rule tested in
\cref{sec:closed-loop-test}. The projected closed loop changes with the
iterate.

\subsection{From a CARE residual to stability and forward error}\label{sec:care-stability}
Let $R=R_{\rm C}(X_Y)$ and $\widehat A_{\rm c}=A^T-CC^TX_Y$. For a symmetric solution $X$, subtracting the equations at $X$ and $X_Y$ gives, with $\Xi=X-X_Y$,
\begin{equation}\label{eq:care-increment}
 \widehat A_{\rm c}^T\Xi+\Xi\widehat A_{\rm c}=-R+\Xi CC^T\Xi .
\end{equation}
If the computed closed loop is stable, the linear part is an invertible Lyapunov operator. To see why a separate stability check is needed, take $A=-1$ and $F=C=1$. The scalar residual is $-2x-x^2+1$, and both roots $x=-1\pm\sqrt{2}$ have zero residual. Their closed-loop coefficients $-1-x$ have opposite signs. We first check the stability of the computed approximation, then estimate the effect of the quadratic term.

\paragraph{A full-order stability check}
For this construction assume that $A$ is strictly dissipative, meaning that its symmetric part is negative definite. Define $H_0=-\sym(A)\succ0$ and
$\mu=\norm{C^T H_0^{-1}C}_2$. If $C=0$, the closed loop is stable by dissipativity. Otherwise $CC^T\preceq\mu H_0$, as is seen by scaling with $H_0^{-1/2}$. Use the candidate $P=X_Y+\mu^{-1}I$. Expanding yields
\begin{align}
 \widehat A_{\rm c}^TP+P\widehat A_{\rm c}
 &=R-FF^T-PCC^TP-2\mu^{-1}H_0+\mu^{-2}CC^T\nonumber\\
 &\preceq R-\mu^{-1}H_0 .\label{eq:stability}
\end{align}
In particular, $P\succ0$ and $\mu\norm R_F<\lambda_{\min}(H_0)$ imply full-order stability. One lower bound for $\lambda_{\min}(P)$ is $\mu^{-1}+\min(0,\lambda_{\min}(Y))\norm U_2^2$. The high-rank CARE experiment uses this stability test with the original-space residual, with $H_0^{-1}C$ and a lower bound for $\lambda_{\min}(H_0)$ supplied by the separable operator.

Sun's residual bound uses the inverse of the Lyapunov operator at the
computed closed loop and the norm of its action on the residual
\cite{SunResidualCARE}. The following version uses the same quadratic
smallness argument in coordinates scaled by the stability witness $P$.
This scaling gives upper bounds for the needed constants using $P$ and its
Lyapunov inequality. Any witness satisfying that inequality can be used
in the theorem. The dissipativity assumption above is specific to the
explicit construction of the witness.

\begin{theorem}[Local CARE forward error]\label{thm:care-local}
Let $X_Y$ be symmetric. Suppose $P\succ0$ satisfies $-\widehat A_{\rm c}^TP-P\widehat A_{\rm c}\succeq dI$ with $d>0$. Write $p_-,p_+$ for the extreme eigenvalues of $P$, and set
\[
 m_0=p_+/d,\qquad n_0=\norm{C^TPC}_2,\qquad \delta=\norm R_F/p_- .
\]
In the scaled coordinates, $m_0$ bounds the inverse linearized operator, $n_0$ measures the strength of the quadratic term, and $\delta$ bounds the residual norm. If $4m_0^2 n_0\delta<1$, set $r=2m_0\delta/(1+\sqrt{1-4m_0^2n_0\delta})$. The CARE has a unique symmetric stabilizing solution $X$. It satisfies
\begin{equation}\label{eq:local}
 \norm{X-X_Y}_F\le p_+r,\qquad
 \norm{X-X_Y-\Xi_{\rm N}}_F\le p_+m_0n_0r^2 ,
\end{equation}
where $\Xi_{\rm N}$ solves $\widehat A_{\rm c}^T\Xi_{\rm N}+\Xi_{\rm N}\widehat A_{\rm c}=-R$.
\end{theorem}

The proof, given in the supplement, scales the increment by $P^{-1/2}$ and uses the decay of the scaled closed loop to bound the inverse Lyapunov operator by $m_0$. The first inequality then bounds the full error. The second shows when the Newton correction predicts that error, with a remainder quadratic in the radius. The sufficient smallness condition is stricter than the stability check. In the reported large runs we use stability and the original-space residual to assess acceptance.

\paragraph{Constants available from the stability check}
For the dissipative witness in \eqref{eq:stability} one can take
$d=\lambda_{\min}(H_0)/\mu-\norm R_F$ whenever it is positive.
Write $U=Q R_U$ in a thin Euclidean QR. On $\range(U)$ the matrix $P$ has the small representation $\mu^{-1}I+R_U Y R_U^T$, and it acts as $\mu^{-1}I$ on the orthogonal complement. This gives $p_-$ and $p_+$ from a small eigenvalue problem after the original-space check. Also,
\[
 C^TPC=\mu^{-1}C^TC+C_r^T Y C_r .
\]
The radius bound on the forward error can thus be evaluated without solving an additional large Lyapunov equation. The Newton correction in \eqref{eq:local} describes the first-order error even when one uses only the radius bound. For larger feedback the sufficient smallness condition in \cref{thm:care-local} can be more restrictive than stability, as illustrated in \cref{sec:closed-loop-test}.
\section{Numerical experiments}\label{sec:numerics}
The main timing comparison is in \cref{tab:high-rank-compact-stopping}. Across two batches, SGS1 reduced solve time by 31--48\% for the high-rank Sylvester test and 46--72\% for CARE. \Cref{sec:small-faster} uses the phase times to explain when cheaper basis updates affect total time. In the Chipcool1 test in \cref{sec:chipcool}, shifted solves dominate the cost with the supplied outputs, leaving little time to save in orthogonalization. Finally, \cref{sec:nie-dai} compares SGS1 with full-block rational Arnoldi on two grid sizes and then varies the spectral support of the forcing at fixed rank. In these comparisons the expansion widths and shift rules can differ. Dimension per side counts long basis columns on that side.

\subsection{What the comparison holds fixed}
The tangential-method comparison pairs each classical method from \cref{sec:select} with SGS1. We use the same input, block width, budget, shifted solver, and original-space residual target within each problem. Each method maintains its own projection and computes its own tangential directions. In the generated benchmarks the shared fixed schedules are taken from separate forcing samples. In the online tests each method selects shifts from its own projected quantities using the same rule. A shared fixed sequence controls the choice of poles. The online timing includes the cost of choosing them.

\paragraph{Timing and independent checks} The main timing table uses the first single-thread run of each configuration on an AMD EPYC 9V74 processor. The supplement reports repeated measurements. \Cref{sec:chipcool} describes the repetitions for Chipcool1. The stopping calculations are part of the solve time. Independent Householder residual evaluation takes place after the solve, using four BLAS threads under the same protocol for all three methods. The CARE validation includes a full-order closed-loop check. We report validation time separately. \paragraph{Basis costs} We use the sketch described in \cref{sec:select}. The basis timing includes applying the sketch to candidate blocks, maintaining the short QR, and updating the long basis. Sketching the operator actions belongs to the projection phase. The supplement specifies the matrix generators, shifts, and timing categories.

\subsection{Changing the poles and directions separately}\label{sec:controlled-poles}
We use a small problem on which the forward error can be computed directly. Both coefficients are diagonal. Their spectra are logarithmically spaced on $[2,128]$ and $[40,2560]$, with $224$ and $256$ points, respectively. Each forcing factor has four Gaussian columns of unit length. With left and right eigenvalues $\lambda_i$ and $\nu_j$, the reference has entries $X_{ij}=(FG^T)_{ij}/(\lambda_i+\nu_j)$. The energy norm weights the squared error at entry $(i,j)$ by $\lambda_i+\nu_j$.

We use two pole protocols. The first chooses the filter zeros $\alpha_i$ across the left spectral interval and $\beta_i=20\alpha_i$ across the right interval. In the shared protocol $\beta_i=\alpha_i$. The comparison thus keeps the right solve shifts fixed and changes the left ones. Each protocol has three directional rules. Complete blocks add four columns per side. Residual-selected blocks add two, chosen using \eqref{eq:target-res} with the test and solve shifts equal. The fixed-direction control also adds two but repeatedly uses the first two forcing columns. The initial space in each run contains all four forcing columns. All projections here are Euclidean so that the experiment isolates the approximation spaces.

\begin{table}[htbp]
\caption{Changing the pole sequences and the directional rule on the diagonal
Sylvester problem. The table reports the results after eight expansions.
The pole factor $\theta_k$ and direction term $\norm{\mathcal G_k}_{\mathcal L}$ are defined in \cref{thm:syl-energy}. The direction gap and the energy error are divided by the energy norm of the reference solution.}
\label{tab:controlled-poles}
\centering\small
\setlength{\tabcolsep}{4pt}
\begin{tabular}{@{}llrrrr@{}}
\hline
Shifts & Directions & Dim. & Pole factor & Direction gap & Energy error \\
\hline
Separate & Complete & 36 & $4.72\times10^{-3}$ & $1.79\times10^{-12}$ & $2.17\times10^{-7}$ \\
Separate & Residual-selected & 20 & $4.72\times10^{-3}$ & $2.79\times10^{-4}$ & $2.41\times10^{-4}$ \\
Separate & Fixed & 20 & $4.72\times10^{-3}$ & $8.64\times10^{-1}$ & $5.24\times10^{-1}$ \\
Shared & Complete & 36 & $1.28\times10^{-2}$ & $9.17\times10^{-15}$ & $3.69\times10^{-6}$ \\
Shared & Residual-selected & 20 & $1.28\times10^{-2}$ & $5.23\times10^{-4}$ & $4.92\times10^{-4}$ \\
Shared & Fixed & 20 & $1.28\times10^{-2}$ & $8.64\times10^{-1}$ & $5.24\times10^{-1}$ \\
\hline
\end{tabular}
\end{table}

After eight steps the separate sequences give a pole factor $4.72\times 10^{-3}$, versus $1.28\times10^{-2}$ for the shared sequence. With complete blocks, the relative energy errors are $2.17\times10^{-7}$ and $3.69\times10^{-6}$, respectively. The absolute values of the pole factors overestimate the corresponding errors, while the comparison identifies the better sequence at this checkpoint. At the second step the same ranking of the factors accompanies errors in the opposite order. For complete blocks and Euclidean Galerkin projection, the factor bounds the relative energy error by \cref{thm:syl-energy}. Its ranking can differ from the ranking of forward errors.

The width-two tests show why both quantities in the bound matter. With the separate sequences, the energy error after eight steps is $2.41\times10^{-4}$ with residual selection and $5.24\times10^{-1}$ with fixed directions. Both have dimension 20 per side and exactly the same pole factor. In the latter case the relative norm of the omitted left component in \eqref{eq:space-lower} is $0.155$. Changing the projection within this trial space could not remove that part of the Frobenius error. The direction term in \cref{thm:syl-energy} detects this loss of coverage.

\paragraph{Equal solve budgets for a nonnormal problem}
We also compare directions on the convection--diffusion problem of
Example~6.1 in \cite{PalittaSchweitzerSimoncini}, with $90{,}000$ unknowns on each side
and forcing rank 32. We prescribe the same sequence of actual shifts $\tau$ in
all runs and set the test shift $s=1.35\tau$. One run takes the leading 16 right
singular vectors of the sketched transfer residual at $s$ for each side.
In each of three controls, we use a fresh 16-dimensional Gaussian subspace in
the forcing coordinates at each expansion. All runs use the same forcing,
sketches, SGS1 depth, and shifted coefficient matrices. Every run completes 49 expansions,
or 1568 shifted right-hand sides across both sides, at dimension 816 per side.
We sample all four runs at the same five checkpoints.

\begin{figure}[t]
\centering
\includegraphics[width=\linewidth]{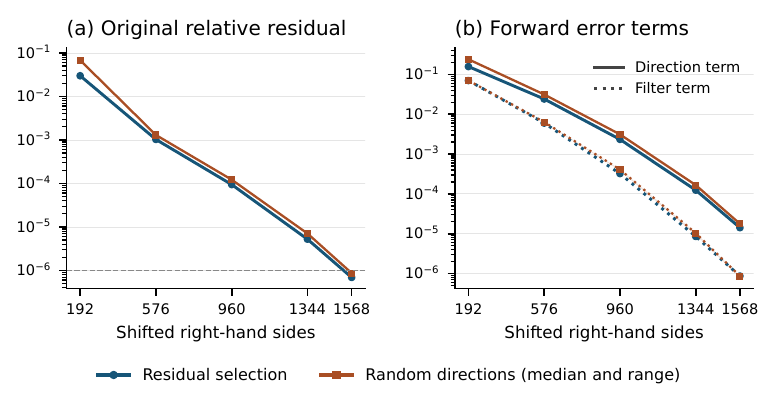}
\caption{Direction selection under the same shifted-solve budget. Panel (a)
uses the Frobenius residual of the original equation, normalized by the norm
of its forcing term. The horizontal line marks the reference target $10^{-6}$.
Panel (b) evaluates the two forward contributions in \eqref{eq:syl-error} on a
shared probe block. The filter term combines the two filtered solutions. The
bands show the pointwise ranges of the three random-direction controls.}
\label{fig:direction-ablation}
\end{figure}

In \cref{fig:direction-ablation}(a), residual selection gives the smallest
original-space residual at each of the five sampled budgets. After six
expansions its residual is $2.99\times10^{-2}$, compared with
$6.62\times10^{-2}$ to $7.27\times10^{-2}$ for the controls. All four runs
are below $10^{-6}$ at the final checkpoint, where the selected residual
is $6.90\times10^{-7}$ and the controls range from $8.47\times10^{-7}$ to
$8.70\times10^{-7}$. Thus the difference is smaller at the end of the comparison.

Panel (b) shows how the difference appears in the Sylvester error identity.
The full-space filter is common to all four runs. The reduced filter still
depends on the trial spaces, so the combined filter term can differ across
runs. At the final checkpoint the direction term is $1.42\times10^{-5}$
with residual selection and $1.77\times10^{-5}$ to $1.87\times10^{-5}$
in the controls. The four filter terms lie between $7.97\times10^{-7}$
and $8.66\times10^{-7}$. Residual selection reduces both the original-space
residual and the probe estimate of the directional contribution at all five
checkpoints of this test.

\subsection{An illustration of polynomial and rational space sizes}
To illustrate the difference in basis size, we compare two Euclidean Galerkin solves on a diagonal Sylvester problem. The left and right positive spectra consist of $256$ and $240$ logarithmically spaced points in $[1,10^3]$ and $[2,2\cdot10^3]$. Both methods start with the same Gaussian rank-one forcing factors. The rational method cycles over eight positive logarithmically spaced solve shifts on each side. For the original residual target $10^{-6}$, checked every four columns after initialization, the polynomial spaces first pass at dimension $112$ per side and the rational spaces at $20$. Both use full orthogonalization.

\subsection{Two high-rank examples}
The Sylvester example uses the two $90{,}000$-dimensional convection--diffusion operators in Example~6.1 of \cite{PalittaSchweitzerSimoncini} with viscosity $0.01$. We take a new random forcing block of rank $64$ on each side, expand each space by $32$ columns per step, and set the dimension budget to $1856$ per side. Sparse LU factorizations at six possible shifts are cached separately for the two operators. In the online comparison the spectral norm in \eqref{eq:target-res} scores candidate test shifts on a real grid. The actual shift is the closest cached shift on the logarithmic scale.

The CARE matrix is a separable Dirichlet diffusion operator with $383$ interior points per coordinate, giving order $146{,}689$. The forcing factor has rank $64$ and the control factor has four columns. The block width is $48$ and the maximum dimension is $1408$. A discrete sine transform makes the large shifted solves inexpensive. In the online comparison each method updates its own shift menu every six steps after the initial update. We use the same reduced Newton implementation across all methods.

\begin{table}[t]
\caption{Rank-64 solve times, independent validation times, and SGS1 solve-time savings in the first timing batch. Fixed uses shared prescribed shifts, Online selects shifts during each run, and paired dimensions give the left/right Sylvester basis sizes.}
\label{tab:high-rank-compact-stopping}
\centering
\footnotesize
\setlength{\tabcolsep}{3pt}
\begin{tabular}{@{}llrrrrrrr@{}}
\hline
Shifts & Method & Dim. & Rel. residual & Orth. (s) & Solve (s) & Check (s) & vs.\ MGS2 & vs.\ CMGS \\
\hline
\multicolumn{9}{l}{Sylvester, residual target $10^{-6}$} \\
Fixed & MGS2 & 1344/1344 & $6.58\times 10^{-7}$ & 123.7 & 203.5 & 40.4 & -- & -- \\
 & CMGS & 1344/1344 & $6.58\times 10^{-7}$ & 121.1 & 198.8 & 41.7 & -- & -- \\
 & \textbf{SGS1} & 1344/1344 & $7.31\times 10^{-7}$ & 25.0 & 108.8 & 42.5 & 47\% & 45\% \\
Online & MGS2 & 1344/1344 & $6.60\times 10^{-7}$ & 122.0 & 270.1 & 40.4 & -- & -- \\
 & CMGS & 1344/1344 & $6.60\times 10^{-7}$ & 119.2 & 264.9 & 38.1 & -- & -- \\
 & \textbf{SGS1} & 1344/1344 & $7.27\times 10^{-7}$ & 22.2 & 177.0 & 38.0 & 34\% & 33\% \\
\hline
\multicolumn{9}{l}{CARE, residual target $2\times10^{-6}$} \\
Fixed & MGS2 & 1216 & $1.63\times 10^{-6}$ & 120.8 & 142.5 & 41.6 & -- & -- \\
 & CMGS & 1216 & $1.63\times 10^{-6}$ & 63.5 & 85.0 & 38.8 & -- & -- \\
 & \textbf{SGS1} & 1216 & $1.79\times 10^{-6}$ & 11.5 & 40.5 & 42.2 & 72\% & 52\% \\
Online & MGS2 & 1216 & $1.87\times 10^{-6}$ & 120.5 & 142.4 & 43.5 & -- & -- \\
 & CMGS & 1216 & $1.87\times 10^{-6}$ & 63.8 & 85.5 & 40.7 & -- & -- \\
 & \textbf{SGS1} & 1264 & $1.81\times 10^{-6}$ & 11.4 & 45.9 & 43.8 & 68\% & 46\% \\
\hline
\end{tabular}
\end{table}

All six Sylvester solutions reach the target at left and right dimensions $1344$. The solve-time savings by baseline appear in \cref{tab:high-rank-compact-stopping}. In the online comparison, 22 of 80 individual side-and-step shifts differ between SGS1 and either classical method. The number of steps taken is the same. CMGS reorthogonalizes 38 of 40 blocks on each side in both protocols, which leaves its orthogonalization cost close to that of MGS2. Across the baselines, orthogonalization drops from about 119--124 seconds to 22--25 seconds with SGS1. Factorizations and shifted solves together take about 20--23 seconds per run. Online pole selection takes about 69--71 seconds for all methods. It accounts for much of the smaller relative gain in that comparison.

For CARE, the fixed sequence leads to dimension $1216$ for all three methods. SGS1 adds one more block in the online comparison, returning at dimension $1264$. The original relative residuals of both SGS1 runs are below $2\times10^{-6}$. All six runs pass the full-order stability test. Of the first 24 online expansion steps, 17 actual shifts differ between SGS1 and either baseline. SGS1 reduces solve time by 46--72\% across the two baselines and two shift strategies. The original-residual stopping calculation of the classical methods takes about a quarter of a second. The main change is in orthogonalization. CMGS reorthogonalizes only one block in each CARE run. The classical methods spend about 63--121 seconds on orthogonalization, and SGS1 about 11 seconds. The shifted solves take less than four seconds in every run.

\begin{figure}[t]
\centering
\includegraphics[width=\linewidth]{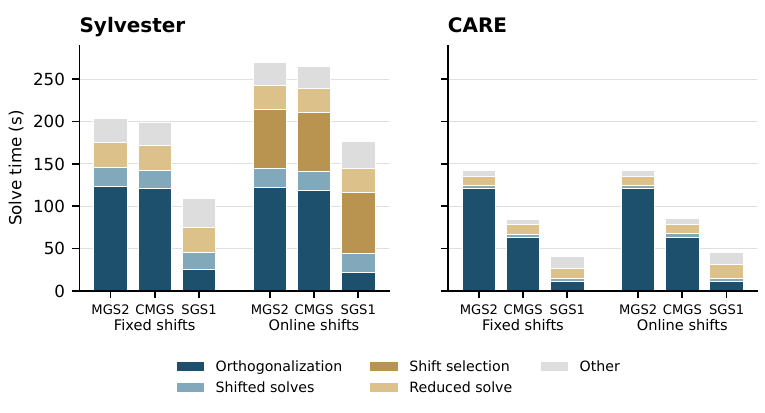}
\caption{Components of the one-thread solve times in \cref{tab:high-rank-compact-stopping}. Shifted solves include factorization when used. Other time includes projection, forming the right-hand sides of shifted systems, stopping calculations, and the remaining iteration work.}
\label{fig:timing}
\end{figure}

\Cref{fig:timing} explains why the largest savings occur in this CARE example. The expensive part of its classical runs is basis construction. The independent checks take about 38--44 seconds per run. If these checks are added to every solve, the elapsed-time reductions relative to the two baselines are 29--38\% for Sylvester and 29--55\% for CARE, across both shift protocols.

An independent replay on the same processor type returns the same
dimensions and shifts. Across both batches the solve-time reductions range
from 31--48\% for Sylvester and 46--72\% for CARE. The supplement reports the
two measured solve-time ranges by method and shift policy.

The supplement also uses rank-64 forcing supported on localized patches of
a convection--diffusion grid. CMGS and SGS1 reach the common
target $10^{-5}$ at the same dimension in that test.

\subsection{The stopping margin and selection depth}\label{sec:depth-tests}
The stopping rule and the selection depth affect different parts of the algorithm. To distinguish them, we ran the rank-64 Sylvester problem with a fixed one-quarter depth and with an angle-based rule. The latter starts at one sixteenth of the budget and doubles the depth until the sine of the smallest principal angle between the new block and the old space reaches $1/2$ in sketch coordinates, or until a ceiling is reached. We set the ceiling at one quarter, one half, or the full current dimension. This gives eight combinations for the first sample, from four depth rules and two shift policies. A second sample, with fixed depth and both shift policies, brings the count to ten.

At a sketch threshold of $10^{-6}$, six of those ten runs stopped above the original-space target $10^{-6}$. Each needed one more block. One early stop occurred with unrestricted widening and a terminal basis condition number of about $3.4$. Lowering the sketch threshold to $8\times10^{-7}$ led all ten runs to dimension $1344$ per side, with original relative residuals between $7.00\times10^{-7}$ and $8.57\times10^{-7}$. Some fixed-depth bases had condition numbers as large as $5.5\times10^6$ at that accuracy. Thus a well-conditioned stored basis does not by itself prevent early stopping, and a high condition number need not prevent reaching this target. We used the fixed one-quarter depth and the $0.8$ threshold factor for the main comparisons.

Selecting fewer columns reduces the multiplication, but gathering those
columns costs time. The supplement compares full and selective updates on
the same candidates from the fixed-shift Sylvester run, using the same
sketch coefficients and block multiplication. At dimension 768 the median
update times are nearly equal. At dimension 1280 they are 187 ms for the
full update and 114 ms for the selective update, including column gathering.
These times measure the physical update on the sampled blocks. 

\subsection{Residuals at higher accuracy}\label{sec:accuracy}
To distinguish early stopping from a loss of attainable accuracy, we continue
SGS1 past its usual stopping point and take independent original-space
residual measurements at selected dimensions. We use rank-64 versions of
the same model problems on $200$ by $200$ grids for Sylvester and $191$ by
$191$ grids for CARE. The shifts are prescribed throughout each run. We
allow larger dimension budgets than in the timing tests. The shallower
Sylvester run and the CARE run use the same absolute selection depths as
their timing counterparts. The second Sylvester run changes the depth to
half the dimension budget, with the same shifts and sketches. The
supplement describes the settings and accuracy measurements.

\begin{figure}[t]
\centering
\includegraphics[width=\linewidth]{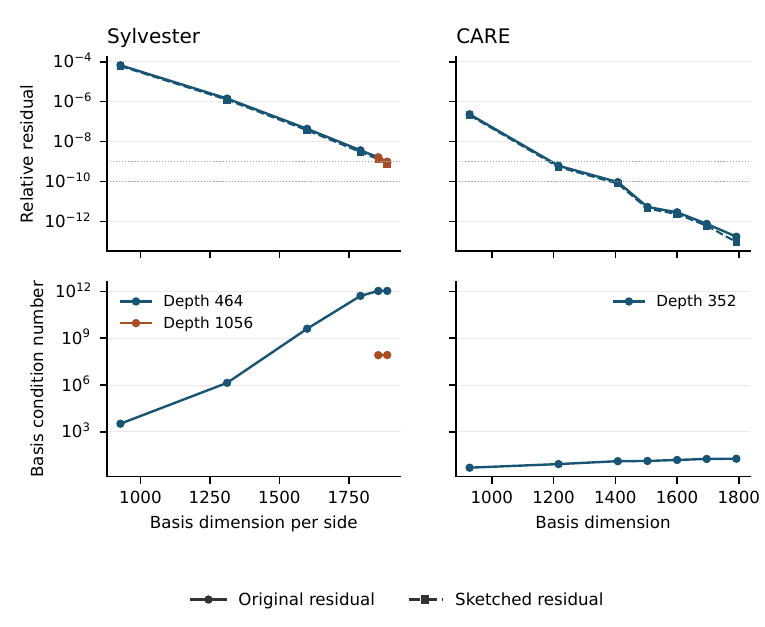}
\caption{Original and sketched relative residuals on fixed-shift SGS1
trajectories. The dotted lines mark $10^{-9}$ and $10^{-10}$. The lower
panels report the condition number of the stored basis, using the larger of
the two values for Sylvester. We connect the sampled checkpoints to guide
the eye.}
\label{fig:accuracy}
\end{figure}

In \cref{fig:accuracy}, the Sylvester run with depth 464 reduces the
original residual from $1.42\times10^{-6}$ at dimension 1312 to
$1.61\times10^{-9}$ at dimension 1856. Over the same interval the larger
stored-basis condition number grows from $1.39\times10^6$ to
$1.07\times10^{12}$. At dimension 1856 the deeper update gives a condition
number of $8.23\times10^7$ and a similar residual, $1.60\times10^{-9}$. The stored basis $V$ can be ill-conditioned even when the normalized basis used for projection, $U=VK_V^{-1}$, is well-conditioned. The embedding bound in \cref{sec:sketch} explains this distinction in exact arithmetic. The triangular change of coordinates remains sensitive to rounding when $V$ is ill-conditioned.
In both runs, the expansion from dimension 1888 fails the numerical rank
test. This test measures the part of the incoming block outside the existing
space before the selective update. Independent replays at dimension 1888
give original residuals of $9.64\times10^{-10}$ and $9.62\times10^{-10}$ for
depths 464 and 1056, respectively. Both reach $10^{-9}$ at the last successful
dimension. The rank failure prevents further expansion on this schedule
toward $10^{-10}$. It occurs even when the deeper update substantially
reduces the condition number of the stored basis.

With the same test and solve shifts, MGS2 rejects the next block at
dimension 1536, where the original relative residual is $7.22\times10^{-8}$.
The two rejection dimensions describe separate trajectories, since the methods use their own tangential directions and rank tests.

For a comparison on a fixed candidate, we revisit the rejected left
block from the shallower SGS1 run at dimension
1888. After a Householder projection onto the complement of the stored
space, the largest and smallest singular values of the remaining block,
relative to the spectral norm of the candidate, are $4.46\times10^{-15}$ and
$7.62\times10^{-16}$. The rejected candidate is therefore nearly redundant
in the original coordinates as well.

For CARE, the original residual is $6.15\times10^{-10}$ at dimension 1216
and $9.35\times10^{-11}$ at dimension 1408. The full-order stability check
passes at all sampled dimensions. At the final dimension of 1792 the
original residual is $1.73\times10^{-13}$, the sketched residual is
$9.29\times10^{-14}$, and the stored-basis condition number is about 19.
At this point the reduced-equation and shifted-solve relative residuals are
also of order $10^{-13}$, in their respective normalizations. The ratio of
the compact sketched norm to the original residual is $0.54$ at this last
checkpoint. Applying the same sketch directly to the independently
reconstructed residual gives a ratio of $0.92$. The discrepancy between the compact evaluation from \cref{sec:sketch}
and the direct calculation arises near the accuracy of the
underlying solves. The supplement compares the two ratios at each sampled
checkpoint. At this accuracy, the compact estimate needs an independent
check even with the $0.8$ margin.

\subsection{What the phase times say about total time}\label{sec:small-faster}
The reduction in orthogonalization time has to cover any increase in the other phases. To make this precise, take either classical solver as the reference. Let $T_o,T_s$ denote the solve times and $O_o,O_s$ their orthogonalization components. Let $B_j=T_j-O_j$ for $j=o,s$. Then
\begin{equation}\label{eq:time-breakdown}
 \frac{T_o-T_s}{T_o}
 =\frac{O_o}{T_o}\left(1-\frac{O_s}{O_o}\right)
       -\frac{B_s-B_o}{T_o}.
\end{equation}
The first factor $O_o/T_o$ accounts for the baseline. The second factor describes the cheaper basis updates. The final term includes changes in shifted solves, pole searches, projections, and reduced equations. This identity also applies when the methods return at different dimensions. If only orthogonalization changes, the maximum fractional time saving is $O_o/T_o$, attained if that phase costs zero. When sketching also changes the number of expansions or the shifts taken, the resulting change in shifted-system work belongs to $B_s-B_o$.

\begin{figure}[t]
\centering
\includegraphics[width=\linewidth]{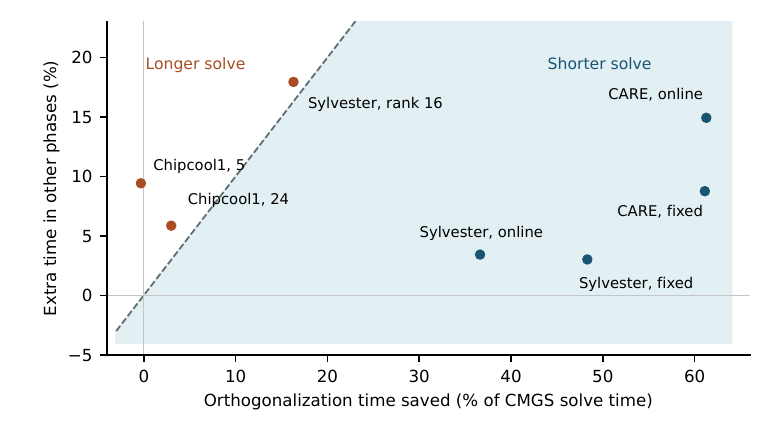}
\caption{Break-even comparison with CMGS. The horizontal axis gives the time saved in basis orthogonalization and the vertical axis gives the change in the other phases. Both are fractions of the corresponding CMGS solve time. A point below the diagonal indicates a shorter solve. The points use the measured phases, including the stopping audit for Chipcool1 and the rank-16 Sylvester control. The numbers after Chipcool1 are the output counts.}
\label{fig:break-even}
\end{figure}

\Cref{fig:break-even} applies the identity using the measured phase times. For example, the augmented Chipcool1 case saves about three percent of the CMGS solve time in orthogonalization, and its other phases add about six percent. A longer basis can move the comparison below the diagonal if the cost of the other phases stays near its previous value. The location also depends on the shifts and the stopping dimension and must be reassessed when either changes.

For example, take CMGS on the rank-64 Sylvester problem. With fixed shifts, $61\%$ of its solve time is orthogonalization. SGS1 uses about $21\%$ of that phase time and gives back $3\%$ of the baseline time in the other phases. This accounts for a $45\%$ overall reduction. With online shifts the orthogonalization share drops to $45\%$, since the shifts now take time to choose. The orthogonalization ratio is similar, and the overall reduction is $33\%$. For online CARE the extra block with SGS1 raises the reduced-solve time. Against CMGS, all remaining phases together give back about $15\%$ of the baseline time. Even in this case the orthogonalization saving is large enough to reduce the total by $46\%$.

A lower-rank Sylvester control sees a different balance. There, CMGS returns in 396 columns per side and guarded SGS1 in 412. The elapsed times are $18.56$ and $18.87$ seconds, respectively. A related rank-64 run reaches 1264 columns per side and takes $168.43$ seconds with CMGS and $112.39$ seconds with guarded SGS1. These control times include their original-space acceptance calculations. Expensive factorizations or a long pole search can lower $O_o/T_o$ in \eqref{eq:time-breakdown} even when the space is large.

\subsection{A controlled use of closed-loop information in CARE}\label{sec:closed-loop-test}
The half-residual in \eqref{eq:care-mixed} depends on the current projected closed-loop matrix. To see whether that dependence can help with shift selection, we keep the SGS1 basis update and residual test fixed and vary the shift rule. A pilot constructs the same first 80 columns in both variants of each run. We then either keep the original six shifts or adjust the lower end of the menu using the ratio of the reduced closed- and open-loop decay rates. The largest shift is unchanged and the intermediate ones are adjusted on a logarithmic scale. The rule uses only projected quantities, and the large shifted solves still use the open-loop matrix.

On a $90{,}000$-dimensional diffusion problem of forcing rank 32, two independent samples reached the original-space relative target $10^{-6}$ at dimensions 736 and 752 with the original menu. Both reached it at dimension 688 with the adjusted menu. This saves three and four expansions, respectively. The independent full-order stability check passes for both shift rules on both samples. The sufficient condition in \cref{thm:care-local} is more conservative and does not pass at these four endpoints. This experiment varies the shift policy within SGS1.

\subsection{Chipcool1 with sparse direct shifted solves}\label{sec:chipcool}
The diffusion CARE in the main timing comparison allows shifted solves by fast sine transforms. To examine the balance of costs with a sparse direct solver, we use the nonsymmetric Chipcool1 thermal model from the SuiteSparse Matrix Collection \cite{ChipcoolData}. The state matrix has order $20{,}082$ and $281{,}150$ nonzeros. We use the supplied state matrix $A_d$, positive diagonal mass matrix $E_d$, single input $B_d$, and five outputs $C_d$, with unit control weight. We also run a higher-rank variant with nineteen additional random outputs, scaled in the descriptor coordinates to the median norm of the five original output rows. This variant keeps the same state, input, and mass matrices and changes only the output data of the model.

The equation in descriptor coordinates is
\begin{equation}\label{eq:chip-descriptor}
 A_d^T X_d E_d+E_d X_d A_d-(E_d X_d B_d)(E_d X_d B_d)^T+C_d^T C_d=0.
\end{equation}
Let $D=E_d^{1/2}$ and let $t_0=10$ be a time scaling. With $X=DX_dD$, the equation takes the form \eqref{eq:care} for
\[
 A=t_0^{-1}D^{-1}A_d^TD^{-1},\qquad
 C=t_0^{-1/2}D^{-1}B_d,\qquad
 F=t_0^{-1/2}D^{-1}C_d^T .
\]
The residual of \eqref{eq:chip-descriptor} is $t_0 D R_{\rm C}(X)D$. Thus a relative tolerance in the original equation uses the norm of $D R_{\rm C}(X)D$, divided by $\norm{DFF^TD}_F$. With a variable mass diagonal the relative residual in the normalized coordinates may be quite different. To screen stopping candidates, we multiply the thin residual factors on the left by $D$. For acceptance we recompute the full residual, including the reduced-equation residual, in Euclidean Householder coordinates. These checks use the same original-equation tolerance $10^{-7}$ for the three basis methods. An independent full-order closed-loop test follows the solve.

\begin{table}[htbp]
\caption{Chipcool1 sparse-direct CARE comparison. Entries are medians over
three serial runs. Rel. residual is for the original descriptor equation.
LU includes factor validation, solves denotes triangular back-substitution,
and basis denotes basis orthogonalization. Total includes the stopping
audit. Every run passed the separate full-order stability check.}
\label{tab:chipcool}
\centering\footnotesize
\setlength{\tabcolsep}{4pt}
\begin{tabular}{@{}lrrrrrr@{}}
\hline
Method & Dim. & Rel. residual & LU (s) & Solves (s) & Basis (s) & Total (s) \\
\hline
\multicolumn{7}{l}{Five supplied outputs} \\
MGS2 & 101 & $8.71\times10^{-8}$ & 9.10 & 1.09 & 0.12 & 10.84 \\
CMGS & 101 & $8.71\times10^{-8}$ & 8.69 & 0.92 & 0.10 & 10.34 \\
SGS1 & 103 & $9.43\times10^{-8}$ & 9.26 & 1.11 & 0.13 & 11.34 \\
\hline
\multicolumn{7}{l}{Twenty-four outputs, including nineteen synthetic} \\
MGS2 & 600 & $4.77\times10^{-8}$ & 8.94 & 4.20 & 2.54 & 25.10 \\
CMGS & 600 & $4.49\times10^{-8}$ & 9.31 & 3.35 & 1.36 & 22.66 \\
SGS1 & 600 & $4.81\times10^{-8}$ & 9.56 & 3.53 & 0.69 & 23.32 \\
\hline
\end{tabular}
\end{table}

Each run starts with an empty LU cache. The same six positive solve shifts are used in the same cyclic order and a factor is reused whenever its shift returns. The block widths are two for the original outputs and twelve for the augmented outputs. Each method chooses its tangential directions independently, and all three use the same reduced Newton solver and residual checks. \Cref{tab:chipcool} reports medians of three serial single-thread runs with rotated method order. The input data and sketch seed are fixed across timing repetitions. The solve time includes the residual acceptance calculation. The separate full-order stability test is reported in the archived timings.

With the five supplied outputs, the two classical methods stop at dimension
101 and SGS1 at 103. For the classical methods, the relative residual in the
normalized coordinates is about $5.8\times10^{-10}$, while the relative
descriptor residual is $8.7\times10^{-8}$. Sparse LU and back-substitution
account for about $91$--$94\%$ of the solve time across the three methods.
Orthogonalization takes about a tenth of a second, roughly $1\%$ of either classical solve. That fraction bounds the time savings from orthogonalization alone if the other costs are held fixed. CMGS performs
only its first pass at all 48 expansions. The small cost of basis
construction leaves little room for a reduction in total time.

With twenty-four outputs, all three methods reach the target at dimension
600. The basis phase takes 2.54 seconds for MGS2, 1.36 seconds for CMGS, and 0.69 seconds for SGS1. CMGS takes a second pass only once
in 48 expansions. Factorization and back-substitution still account for
about $52$--$56\%$ of the solve time using the medians in \cref{tab:chipcool}, and Householder acceptance takes
about five seconds. SuperLU records about 14 million factor entries per
shift. The median SGS1 solve time is about $7\%$ lower than that of MGS2
and close to the CMGS time. The SGS1 time range overlaps those of both baselines across the three
repetitions. All eighteen runs satisfy the descriptor residual
target and pass the independent stability test described in the supplement.
\subsection{Comparison with the block rational Arnoldi method of Nie and Dai}\label{sec:nie-dai}
The preceding comparisons held the tangential block width fixed. Here each solver uses its own expansion and shift rule on the same convection--diffusion Sylvester problem. Let $r$ denote the number of forcing columns. Our Python implementation of Algorithm~4.1 of Nie and Dai \cite{NieDaiBRA} adds all $r$ columns. It orthogonalizes each new block with one sweep of block modified Gram--Schmidt and a thin QR. Each side starts at its smallest singular value and searches its own singular-value interval for the next shift. BRA(5) reuses that shift for five expansions before solving the reduced equation and testing the residual.

For this comparison SGS1 searches the test grid every five expansions and maps the winner to the nearest of six available solve shifts on a logarithmic scale. It recomputes its $r/2$ tangential directions on the current basis at every expansion. It solves the reduced equation and checks the residual every five steps and at every step near the stopping threshold. The sketch has five rows per column of the dimension budget (384 on the smaller grid and 1856 on the larger grid). To update the long vectors, SGS1 computes the sketch coefficients once, then subtracts the contributions of the selected columns in groups of $r$ consecutive old basis indices. Both methods therefore use block matrix products. The five-step intervals add $5r$ columns per side for BRA and $5r/2$ for SGS1.

We used Example~6.1 of \cite{PalittaSchweitzerSimoncini} with viscosity $0.01$, seed 29, and the same forcing factors for both methods on each grid. The iteration and the common Householder check each used one BLAS thread on an Intel Xeon Platinum 8573C. For this accuracy comparison both methods normalize by $\norm{FG^T}_F$ and must pass an independent original-space check at $10^{-6}$. BRA uses its compact residual at that threshold. SGS1 uses the sketch threshold $8\times10^{-7}$.

\begin{table}[htbp]
\centering
\caption{Full-block and tangential solves. Dimension is per side. Total time includes the independent residual check. The larger SGS1 case has two runs. Each other row reports one run.}\label{tab:bra}
\small
\begin{tabular}{rrlrrrr}
\hline
Order & Rank & Method & Dimension & Relative residual & Solve (s) & Total (s)\\
\hline
2304 & 16 & BRA(5) & 336 & $5.17\times10^{-7}$ & 0.89 & 1.11\\
 & & SGS1 & 376 & $6.00\times10^{-7}$ & 2.30 & 2.64\\
90000 & 64 & BRA(5) & 1984 & $5.36\times10^{-9}$ & 235.9 & 440.7\\
 & & SGS1 & 1408 & $6.48\times10^{-7}$ & 150.9--173.9 & 261.2--316.0\\
\hline
\end{tabular}
\end{table}

Table~\ref{tab:bra} shows a change in the relative costs. On the smaller grid BRA(5) finishes in four groups of five steps. On the larger grid, it is still above tolerance at dimension 1664 ($2.33\times10^{-6}$). Its next scheduled check is at 1984, which we allowed beyond the SGS1 budget of 1856. Thus the reported dimension also reflects how often BRA checks for convergence. SGS1 passes at 1408, where verifying the returned factors is cheaper. The grid-based variant lets each solver score shifts using its own projected data. Using the same test grid and six-shift menu as SGS1, BRA(5) took 172.1 seconds to solve the larger problem, within the SGS1 timing range. It stopped at dimension 1664 with verified relative residual $3.99\times10^{-8}$, compared with dimension 1408 for SGS1. With the same independent check, total time was 328.7 seconds in this BRA run and 261.2--316.0 seconds in the two SGS1 runs. Supplementary section~SM5 describes the grid-based BRA variant.

\paragraph{Which forcing directions need a large space?}
A full block expands every forcing direction even when a few directions account for most of the remaining work. Simoncini discusses this motivation in \cite[p.~411]{SimonciniReview}. Druskin, Simoncini, and Zaslavsky observed substantial dimension savings from tangential expansion on Lyapunov problems \cite[Example~6.6]{DruskinSimonciniZaslavsky}. We test this mechanism for a Sylvester equation while keeping all 32 nonzero singular values of $FG^T$ equal. Thus every forcing channel has the same initial weight.

Let $T=\operatorname{tridiag}(-1,2,-1)$ have order 46,080. Set $-A=I+2048T$ and $-B=2I+1536T$. Both have a sine eigenbasis. Here a frequency band specifies support in the sine eigenbasis. On each side we draw $32-h$ directions in the middle frequency band and $h$ directions across the full spectrum. We orthonormalize the narrow directions first, then the broad ones. A rational filter acting on a narrow-band direction only needs to approximate its target over the occupied spectral interval. Increasing $h$ gives the solver more broad-band directions to resolve. The supplement specifies the construction.

BRA(5) uses its own shift rule with the exact singular endpoints of each tridiagonal coefficient. SGS1 adds eight columns per side, refreshes its grid search every five steps, and selects directions at each step. Both solvers use sparse LU and the stopping and validation rules of the preceding comparison. Table~\ref{tab:forcing-modes} gives one single-thread run per entry.
\begin{table}[htbp]
\centering
\caption{Effect of forcing directions at fixed rank 32. Dimension is per side. Solve and total times are in seconds. Total includes independent validation against the relative Frobenius residual target $10^{-6}$.}\label{tab:forcing-modes}
\small
\begin{tabular}{rlrrrr}
\hline
Broad directions $h$ & Method & Dimension & Verified residual & Solve & Total\\
\hline
4 & BRA(5) & 992 & $1.87\times10^{-7}$ & 33.73 & 66.98\\
4 & SGS1 & 272 & $6.31\times10^{-8}$ & 3.76 & 7.60\\
12 & BRA(5) & 1952$^{*}$ & $4.45\times10^{-5}$ & -- & --\\
12 & SGS1 & 392 & $1.51\times10^{-7}$ & 6.46 & 13.15\\
32 & BRA(5) & 992 & $1.06\times10^{-7}$ & 33.52 & 66.83\\
32 & SGS1 & 760 & $9.36\times10^{-7}$ & 30.92 & 51.36\\
\hline
\end{tabular}
\end{table}
With four broad directions, SGS1 reaches the target at dimension 272 and BRA(5) at 992. At the preceding BRA checkpoint, dimension 832, the compact residual was still $2.58\times10^{-5}$. At $h=12$, the BRA check at dimension 1152 gave a compact residual of $2.54\times10^{-9}$ and an independent residual of $1.16\times10^{-6}$. The compact estimate thus crossed the threshold while the independently reconstructed residual still exceeded it. At the budget endpoint the independent residual had increased further, as the starred entry shows. We therefore report no time to a verified solution for this run.

\paragraph{How often should the reduced equation be solved?}
A stopping check requires a reduced Sylvester solve. In Table~\ref{tab:forcing-modes}, SGS1 checks initially and every five expansions, then after each expansion once the estimated relative residual falls below $2\times10^{-6}$. With all 32 directions broad this gives 24 reduced solves. BRA(5) solves six reduced equations. Five BRA expansions add 160 columns per side, compared with 40 for SGS1.

To isolate the effect of check frequency, we also test three fixed intervals for SGS1. With interval $k$, the first check occurs after $k$ expansions and subsequent checks occur after each further $k$ expansions or at the dimension limit. Each expansion adds eight columns per side. All runs refresh the shift search every five expansions and compute tangential directions at each step.
\begin{table}[htbp]
\centering
\caption{SGS1 stopping checks with 32 broad directions. Each row is one single-thread run. Reduced and Other sum to solve time. The independent original-space residual check gives the Audit time. All times are in seconds.}\label{tab:check-costs}
\small
\begin{tabular}{lrrrrrr}
\hline
Check schedule & Checks & Dimension & Reduced & Other & Audit & Total\\
\hline
Five, then every step & 24 & 760 & 9.35 & 21.57 & 20.44 & 51.36\\
Fixed five & 19 & 792 & 6.40 & 23.44 & 25.04 & 54.89\\
Fixed ten & 10 & 832 & 4.18 & 26.19 & 24.62 & 54.98\\
Fixed twenty & 5 & 832 & 2.66 & 26.09 & 24.45 & 53.20\\
\hline
\end{tabular}
\end{table}
Table~\ref{tab:check-costs} shows how the work shifts between phases. At dimension 752 the estimated residual still exceeds the stopping threshold. The near-target checks detect convergence at 760. With fixed intervals of ten or twenty steps, the next scheduled dimension is 832. Both schedules return the same verified relative residual, $1.34\times10^{-7}$. The twenty-step schedule avoids five reduced solves along the way. For 12 broad directions the fixed intervals of five, ten, and twenty steps first detect convergence at dimensions 392, 432, and 512. In that case the extra expansions and larger terminal audit raise total time from 13.29 to 15.31 to 21.54 seconds. With four broad directions the ten-step schedule checks at dimension 272 and passes. The twenty-step schedule skips that dimension, and the next candidate block fails its numerical rank test before another check.

\section{Conclusions}\label{sec:conc}

Sketching and selective orthogonalization reduce the cost of building
large tangential rational Krylov bases for Sylvester and CARE problems.
The largest savings over MGS2 and CMGS occur when full-basis
orthogonalization dominates and shifted solves are inexpensive.
With the five supplied outputs in Chipcool1, sparse shifted solves
dominate and the total time changes little.

For Sylvester, the finite-step error identity separates the effects
of the poles and the selected directions. The pole-dependent contour
bound applies to complete block spaces. The energy bound also accounts
for sketching the projection when the Sylvester operator is self-adjoint
and positive definite. For CARE, the half-residual identity motivates
the projected closed-loop shift rule, and an independent residual
supports a separate full-order stability check.

BRA(5) is faster on the smaller convection--diffusion problem. SGS1
reaches the verified tolerance with fewer basis vectors and less time on
the larger problem. With a common shift grid and solve menu, the two
solve times are close. The fixed-rank frequency-band tests show the
largest dimension savings when only a few forcing directions span
the full spectral range.

\paragraph{Data and code}
The code, run records, and exhibit scripts accompany the paper. The top-level \texttt{README.md} in the accompanying reproducibility archive explains how to regenerate the tables and figures.
\section*{Declarations}
\textbf{Use of AI tools.}
OpenAI ChatGPT and Codex assisted with exploratory mathematical derivations, proof checking, literature comparison, manuscript drafting and editing, and the development and testing of code, numerical experiments, and reproducibility materials.
Anthropic Claude and Perplexity AI provided feedback on the mathematical exposition, experimental interpretation, and readability.
The authors assume responsibility for all content.

\bibliographystyle{siamplain}
\bibliography{references}
\end{document}


\maketitle
\section{Additional error analysis}\label{sec:supp-analysis}
\subsection{The rational interpolation remainder}
Use the notation from \cref*{M-sec:syl-exp} of the main text. Apply the polynomial interpolation remainder to the analytic function $h_t(z)=q(z)e^{-tz}$. For $z$ inside the contour and away from the nodes and poles, this gives
\[
 e^{-tz}-p_t(z)/q(z)
   =\frac{\omega(z)}{q(z)}\frac{1}{2\pi i}
       \int_\Gamma\frac{q(\zeta)e^{-t\zeta}}{\omega(\zeta)(\zeta-z)}\,d\zeta.
\]
The formula extends across the nodes by analyticity. For example, it follows from the Cauchy formula by subtracting the interpolating polynomial and observing that $(h_t-p_t)/\omega$ is analytic inside the contour. The integral of $p_t(\zeta)/[\omega(\zeta)(\zeta-z)]$ is zero since all its poles are inside and it decays like $|\zeta|^{-2}$ outside. Analytic matrix functional calculus replaces $z$ by $D$, so the Cauchy kernel becomes $(\zeta I-D)^{-1}$ and the leading factor becomes $\psi(D)$. This works also when $D$ has Jordan blocks and gives the constants used in \cref*{M-eq:exp-bound}.

\paragraph{The two-sided bound}
If the spectra of $M,N,H_M,H_N$ lie in the open right half-plane, then
\[
 X=\int_0^\infty (e^{-tM}F)(e^{-tN}G)^T\,dt .
\]
The reduced solution has the same formula with $H_M,H_N,f,g$. These representations follow by differentiating the integrands and evaluating the endpoint terms. Write $P(t)=e^{-tM}F$, $\widehat P(t)=Ue^{-tH_M}f$, and likewise $Q(t)=e^{-tN}G$, $\widehat Q(t)=We^{-tH_N}g$. Subtracting the integral formulas gives
\begin{equation}\label{eq:semigroup-split-supp}
 X-X_Y=\int_0^\infty
     \bigl((P(t)-\widehat P(t))Q(t)^T+
            \widehat P(t)(Q(t)-\widehat Q(t))^T\bigr)\,dt .
\end{equation}
Thus it suffices to control the approximation of each exponential acting on its forcing block.

For the left side, let $q_L(z)=\prod_i(z+\beta_i)$. Choose $k+1$ distinct interpolation nodes $\theta_j$ inside a contour $\Gamma_L$ that encloses both $\sigma(M)$ and $\sigma(H_M)$, has no zeros of $q_L$ on or inside it, and lies in $\Re z\ge\eta_L>0$. For real positive spectra one can place real nodes across the spectral interval. Put $\omega_L(z)=\prod_j(z-\theta_j)$ and $\psi_L=\omega_L/q_L$. Interpolate $q_L(z)e^{-tz}$ at the nodes by a polynomial $p_t$ of degree at most $k$. The complete left block space makes $(p_t/q_L)(M)F=U(p_t/q_L)(H_M)f$, by the polynomial argument in the proof of \cref*{M-thm:syl-error}. Thus $P(t)-\widehat P(t)$ is the difference of the two interpolation remainders. Use $q_R(z)=\prod_i(z+\alpha_i)$ and the corresponding $\Gamma_R,\eta_R,\omega_R,\psi_R$ on the right.

The Cauchy formula and the rational interpolation remainder give
$\norm{e^{-tD}}_2\le B_D e^{-\eta t}$ and
$\norm{e^{-tD}-(p_t/q)(D)}_2\le C_D e^{-\eta t}$.
For the second estimate the scalar remainder is $\psi(z)$ times the Cauchy integral of $q(\zeta)e^{-t\zeta}/\omega(\zeta)$ with kernel $(\zeta-z)^{-1}$. Replacing that kernel with the resolvent and taking norms gives the stated constant. In the same way an analytic rational filter $a$ satisfies $\norm{a(D)}_2\le B_D\max_{z\in\Gamma}|a(z)|$ for a contour avoiding its poles.

On substituting the estimates in \eqref{eq:semigroup-split-supp}, both
products have the common time factor $e^{-t(\eta_L+\eta_R)}$. The
coefficient is $c_L B_N\norm G_F$ for the first product. For the second,
it is $\norm U_2 B_{H_M}\norm f_F c_R$. Integrating the common factor
gives \textup{(\ref*{M-eq:exp-bound})}.

\subsection{How the sketch changes a compression}
Consider the left Sylvester trial space with a Euclidean orthonormal basis $Q_L$. The right-side argument uses $N$, $Q_R$, and $S_R$ in place of $M$, $Q_L$, and $S_L$. On the left, let
$H_o=Q_L^TMQ_L$ and $E_o=MQ_L-Q_LH_o$. In the basis $Q_L$, the sketched compression is $H_s=(S_LQ_L)^\dagger S_LMQ_L$, where $\dagger$ denotes the Moore--Penrose pseudoinverse. Suppose $S_L$ preserves squared norms within $1\pm\varepsilon$, with $\varepsilon<1$, on $\range([Q_L,MQ_L])$. Since $Q_L^TE_o=0$,
\[
 H_s-H_o=(Q_L^TS_L^TS_LQ_L)^{-1}Q_L^T(S_L^TS_L-I)E_o.
\]
The first factor has norm at most $(1-\varepsilon)^{-1}$. The squared norm bound on the joint subspace means that the restriction of the symmetric form $S_L^TS_L-I$ to that subspace has norm at most $\varepsilon$. Consequently
\[
       \norm{H_s-H_o}_2\leq\frac{\varepsilon}{1-\varepsilon}\norm{E_o}_2.
\]
If $\norm{(zI-H_o)^{-1}}_2\norm{H_s-H_o}_2<1$, a Neumann series bounds the new resolvent by the old norm divided by one minus this product. Like the sketch-residual inequality in the main paper, this is a conditional statement on the realized space. If a small Sylvester side is handled exactly its corresponding directional differences vanish identically.

\subsection{A rank-one formula for the CARE half-residual}
Assume that $F$ has one column and that $\range(U)$ is the complete rational space of dimension $m$ for $F$, with denominator $q$ of degree $m-1$. Let $p(z)=\det(zI-H)$, $\psi=p/q$, and $\chi(w)=q(-w)/p(-w)$. Assume that $q$ is nonzero on the spectra of $A,H$, that $p(-K_{\rm c}^T)$ is nonsingular, and that the full mixed Sylvester equation with coefficients $A,K_{\rm c}^T$ is uniquely solvable. Then
\begin{equation}\label{eq:care-factor}
       R_{1/2}=\psi(A)F f^T\chi(K_{\rm c}^T).
\end{equation}

To prove this, the kernel $(1-\psi(z)\chi(w))/(z+w)$ first cancels its factor $z+w$. After cancellation it is a rational function in $z$ of type $(m-1,m-1)$ with denominator $q(z)$, whose coefficients are rational in $w$. Apply the full-space kernel to the forcing $-Ff^T$ of the mixed equation, and apply the reduced kernel to $-ff^T$. The complete rational space gives exactness on each coefficient of the kernel in $z$, as proved for Sylvester in the main paper. The lifted reduced and full kernel products therefore agree. The remaining filtered term of the reduced mixed solution vanishes because $\psi(H)=0$. If $Z$ is the full mixed solution, this gives $Z-UY=\psi(A)Z\chi(K_{\rm c}^T)$. Acting with the mixed Sylvester operator on both sides and using the definition of $R_{1/2}$ yields \eqref{eq:care-factor}. The argument uses matrix functions of $K_{\rm c}^T$ and permits Jordan blocks. In Euclidean Galerkin coordinates, the formula recovers the rank-one connection in \cite[Theorem~5.4]{SimonciniCARE}. Formula \eqref{eq:care-factor} requires the complete rational space. For high-rank tangential expansions we use the half-residual identity of the main paper.

\subsection{Proof of the local CARE estimate}
We prove \cref*{M-thm:care-local}.
Let $R$, $P$, and $\widehat A_{\rm c}$ be as in the theorem. The fixed-point equation comes from \cref*{M-eq:care-increment}. The unknown is a real symmetric matrix, and the Lyapunov inverse preserves symmetry.

Set $Z=P^{-1/2}(X-X_Y)P^{-1/2}$. The transformed closed-loop matrix $P^{1/2}\widehat A_{\rm c}P^{-1/2}$ has symmetric part bounded above by $-I/(2m_0)$. The transformed Lyapunov inverse therefore has norm at most $m_0$ in the Frobenius norm, by integration of its two stable exponential factors. The transformed forcing has norm at most $\delta$, and the quadratic term at $Z$ has norm at most $n_0\norm Z_F^2$. The fixed-point map sends the ball of radius $r$ into itself because $m_0(\delta+n_0r^2)=r$. Its Lipschitz constant there is bounded by $2m_0n_0r<1$. The transformed closed-loop perturbation at the fixed point has norm at most $n_0r<1/(2m_0)$, so stability persists. Removing the linear term in the fixed-point equation bounds the remaining term by $m_0n_0r^2$. Two stabilizing symmetric solutions coincide, since their difference satisfies a homogeneous mixed Sylvester equation with stable closed-loop coefficients on the left and right. Returning to the original coordinates proves \textup{(\ref*{M-eq:local})}.
\section{Implementation and reproducibility}\label{sec:supp-impl}
\subsection{Basis and projection updates}
For an active side with stored basis $V$ and sketch $\mathsf S$, we store $V$, the factors in $\mathsf S V=Q_VK_V$, and the sketched operator actions. On the $A$ side, $\mathsf S$ is $S_L$ for Sylvester and $S$ for CARE, and the projected matrix in the normalized basis $U=VK_V^{-1}$ is $(Q_V^T\mathsf S AV)K_V^{-1}$. The right Sylvester side uses the corresponding factors for $B$ and $S_R$. When the new sketch is available before the physical update, we apply the same subtraction in sketch space and reuse the resulting block if the factor check passes. Otherwise we recompute the sketch.

Both orthonormal baselines use a rank-$r$ defect representation. In the implementation a Gram matrix for the thin defect support is updated through the projections of $AF$ onto new basis columns. A Cholesky factor gives its thin norm factor when the Gram matrix is sufficiently positive. A thin QR of the physical defect support provides the fallback. For CMGS, if $Z_0,Z_1$ denote the candidates before and after the first pass, the two Cholesky factors of $Z_i^TZ_i$ are $R_i$. The threshold test is on $\sigma_{\min}(R_1R_0^{-1})$. The formula follows by writing the squared factor norms of $Z_i x$ and changing the variable to $R_0x$.

The timing runs use positive real solve shifts. With real coefficients and conjugate-compatible right-hand sides, a complex conjugate pair can instead be handled by appending the real and imaginary parts together.

\paragraph{A reduced CARE can lack a stabilizing solution}
Let $A=-\operatorname{diag}(1,2)$, $U=F=(1,1)^T/\sqrt{2}$, and
$C=(1,-1)^T/\sqrt{2}$. The one-row sketch $S=\sqrt{2}(3,-2)$
preserves norms on $\range(U)$ because $SU=1$. Yet
$H=(SU)^TSAU=1$, $f=1$, and $C_r=U^TC=0$. The reduced
equation is $2Y+1=0$, and its closed-loop coefficient is $1$
for every $Y$. Even an exact solve of this reduced equation cannot
produce a stabilizing solution.

\subsection{Runs and timing}
For the MGS comparisons we use centered differences on a $300$ by $300$ grid for each Sylvester operator. In the convention of the matrix generator, the equation is $AX+X B_{\rm gen}+FG^T=0$. The right trial-space operator in the paper is $B=B_{\rm gen}^T$. The actual shift menu is $\{8,32,128,512,2048,8192\}$. For fixed shifts the archived sequence includes both the test shifts and the actual shifts. In the online experiment the test grid consists of 49 logarithmically spaced points on $[0.4,16384]$. Both sides search independently. Every sixth search evaluates the full grid. The other searches use a candidate subset with the same selection rule for all methods. Supplementary full-grid checks are timed separately. Cached factorizations and solves are part of solve time.

The CARE matrix discretizes diffusion with coefficient $0.006144121636284723$ on a uniform square grid with homogeneous Dirichlet boundary conditions. The control block consists of the first four products of one-dimensional sine modes with frequencies from $\{1,2\}$, scaled by 8. The first four forcing columns combine these modes with Gaussian noise. The remaining columns are Gaussian. The product norm of the forcing is scaled to one. The shifted solve uses the separable sine transform. The first three solve shifts are $0.3,2,12$. In the fixed comparison the following steps cycle over a prespecified menu, preserving the iteration index modulo the menu length. In the online comparison, start with the six-point menu $(0.3,2,12,72,432,2592)$. At steps $3,9,15,\ldots$ among completed expansions, let $\gamma_o,\gamma_c$ be minus the largest real parts of the projected open- and closed-loop eigenvalues. Compute a new menu by multiplying each original menu value $\tau_j$ by
$(\gamma_c/\gamma_o)^{w_j}$, with
$w_j=\log(\tau_{\max}/\tau_j)/\log(\tau_{\max}/\tau_{\min})$.
A failed update retains the previous menu. The maximum value is unchanged on accepted updates. The test shift for a tangential expansion is $1.35$ times the solve shift. The reduced solver reuses the preceding solution as a Newton initial estimate and falls back to a dense solve if needed.

The high-rank comparisons with MGS2 and CMGS use random seed 29. Reduced equations and residuals are normally checked every three steps and at each step near the target. CARE also checks at menu updates. Terminal validation uses four BLAS threads and the same Householder compression of the physical residual factors for all methods. For CARE, the stability check uses those coordinates and \textup{(\ref*{M-eq:stability})}.

\section{Additional numerical checks}\label{sec:supp-num}
\subsection{Repeatability of the main timing comparisons}
The first batch supplies the phase breakdown in the main text. The second
batch replays all twelve configurations on the same processor type with the
same single-thread solve protocol, forcing samples, and, where applicable,
sketch seeds. The stopping dimensions and realized shifts agree across
the batches. The ranges in \cref{tab:repeat-fixed} describe the observed
variation across the two batches, without extrapolating to other machines.
The reproduction archive also records a separate fixed-shift SGS1 replay.
\begin{table}[!htbp]
\caption{Two independent serial timing batches on the AMD host. Each range gives the two observed solve times in seconds, with the first observation as reported in the main timing table. The original-space residual target holds in both batches, as does the CARE stability check.}
\label{tab:repeat-fixed}
\centering\small
\begin{tabular}{@{}llrr@{}}\hline
Equation & Basis update & Fixed shifts & Online shifts \\ \hline
Sylvester & MGS2 & 203.5--207.0 & 270.1--272.0 \\
 & CMGS & 198.8--200.8 & 264.9--269.0 \\
 & SGS1 & 108.0--108.8 & 177.0--186.0 \\
CARE & MGS2 & 142.5--142.8 & 142.4--143.2 \\
 & CMGS & 85.0--86.9 & 85.5--87.9 \\
 & SGS1 & 39.9--40.5 & 45.9--46.2 \\
\hline\end{tabular}
\end{table}

\subsection{Settings for the higher-accuracy tests}
For \cref*{M-sec:accuracy}, the Sylvester run uses the fixed replay sequence
from the corresponding timing run, cycling its last six test/solve pairs on
each side after the recorded sequence ends. The CARE run uses the fixed menu
from the main comparison and sets the relative stopping tolerance of its
reduced Newton solve to $2\times10^{-13}$. The maximum dimensions are 2112 per
side and 1792. The Sylvester selection depths are 464 and 1056. The CARE
depth is 352. The two Sylvester runs use the same realized sketches. These diagnostics continue to the dimension budget or the first failed
rank test.

The last successful Sylvester dimension is audited in separate replays
with the same sketches and shifts. These replays form the reduced solution
at the audit point and skip periodic reduced solves. The fixed-shift
expansion uses only the projected shifted-system residual and is independent
of the reduced matrix-equation solution.

The MGS2 comparison uses the same test and solve shifts, initial forcing
blocks, and width. Its directions are computed from its own projected
shifted-system residual. It rejects a width-$32$ candidate when the
smallest singular value of its orthogonalized block, divided by the
candidate Frobenius norm, falls below $10^{-12}$. SGS1 uses a threshold
of $8u_{\rm mach}$ on the smallest singular value of the projected sketch,
divided by the spectral norm of the candidate sketch. Here
$u_{\rm mach}=2^{-52}$ is the distance from $1$ to the next double.

At a checkpoint we evaluate the physical residual in independent Householder
coordinates and estimate the stored-basis condition number from the singular
values of the corresponding triangular factor. We also record the reduced
residual norm divided by the norm of the original forcing term and the
largest relative shifted-solve residual measured up to that point. The
accuracy runs are separate from the timing experiments.
At the terminal CARE checkpoint the smallness quantity
$4m_0^2n_0\delta$ in \cref*{M-thm:care-local} is $2.10\times10^{-4}$,
and the resulting absolute Frobenius error bound is $5.34\times10^{-9}$.

\begin{figure}[htbp]
\centering
\includegraphics[width=.85\linewidth]{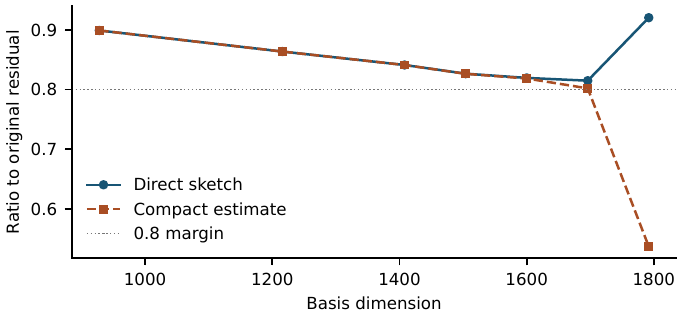}
\caption{CARE residual ratios over the sampled accuracy checkpoints.
The direct sketch applies $S$ on both sides of the residual reconstructed
in physical Householder coordinates. The compact estimate uses the
recurrence. Both are divided by the norm of the reconstructed residual.}
\label{fig:supp-care-ratios}
\end{figure}

\Cref{fig:supp-care-ratios} compares two calculations of the sketched norm
on the same CARE iterates. If the physical audit represents the residual as
$LV_0^T+V_0L^T+F_\perp F_\perp^T$, the direct calculation uses the thin
factors $SL$, $SV_0$, and $SF_\perp$. It shares the original-space audit's
forcing normalization.
At dimension 1792 the directly sketched relative norm is
$1.59\times10^{-13}$. The figure shows how the two evaluations of the
sketched norm separate near the attainable accuracy.

\subsection{Localized Sylvester forcing}\label{sec:localized}
We use the same convection--diffusion coefficients on two $160$ by $160$
grids, with rank-64 forcing built from 64 disjoint patches on each side.
The centers form two offset $8$ by $8$ arrays. Each patch is a squared
truncated quadratic with locally varying amplitudes. The columns are
scaled to have equal norms, so the 64 nonzero singular values of the
forcing matrix are equal. Both methods add 16 columns per side, with
the shifts $4,16,64,256,1024,4096$ applied in cyclic order and the test
shift equal to $1.35$ times the solve shift.

At a target of $10^{-5}$, both CMGS and SGS1 stop at dimension
1168 per side. The original-space relative residuals are
$7.98\times10^{-6}$ and $9.27\times10^{-6}$, respectively. In a separate
run with the same forcing and shifts, CMGS was continued
toward $10^{-6}$ and a candidate block failed the rank test at dimension
1216.

\subsection{Full and selective updates on the same candidates}
On the fixed-shift rank-64 Sylvester run we sample both sides at
dimensions 768, 1024, and 1280. The paired updates share the current basis,
candidate, sketch coefficients, and multiplication kernel. The full update
uses the contiguous basis. The selective update gathers the $464$ columns
chosen by the row norms. Only SGS1 advances the iteration.

\begin{table}[t]
\caption{Median physical update times in milliseconds for identical
width-32 candidates. Selection includes gathering the chosen columns.
The times exclude computing the shared sketch coefficients, copying the
candidate before timing, and updating the sketch QR.}
\label{tab:paired-updates}
\centering
\small
\begin{tabular}{@{}rrrrr@{}}
\hline
& Full & \multicolumn{3}{c}{Selective} \\
Basis dimension & Total & Selection and packing & Multiply & Total \\
\hline
768 & 108.7 & 44.6 & 65.5 & 110.5 \\
1024 & 153.0 & 45.5 & 69.4 & 115.3 \\
1280 & 187.4 & 44.9 & 69.1 & 114.3 \\
\hline
\end{tabular}
\end{table}

Each entry in \cref{tab:paired-updates} is a median over seven timed
repetitions per side on one BLAS thread on an AMD EPYC 9V74. We randomize
the order of the two updates within each repetition after a warm-up.
Selection and packing take about 45 ms at each dimension. At dimension 768
this nearly offsets the arithmetic saving. At the two larger dimensions
the selective update takes less time with the same multiplication kernel.
These are paired update timings along one recorded trajectory.

\subsection{Additional CARE shift details}
For \cref*{M-sec:closed-loop-test}, the slowest decay rates on the common pilot changed from $0.1961$ to $1.2161$ and from $0.1966$ to $1.4715$, respectively, on replacing the projected open loop by the projected closed loop. This gives minimum solve shifts of about $1.86$ and $2.25$, compared to the original $0.3$. In a further test, for Example~5.6 of \cite{SimonciniCARE}, both rules use the same initial shifts and the true absolute residual threshold $10^{-9}$. At control amplitudes $10$, $100$, and $1000$, one SGS1 sample reaches the threshold at dimensions $27,24,22$ with the open-loop interval and $20,18,15$ with the closed-loop interval.

\subsection{Small checks for the Sylvester bounds}
We compare the estimates against dense reference solutions. For a complete-block test of orders 17 and 20 with three forcing columns, the Frobenius error is $2.25\times10^{-8}$. With the directional term evaluated, \textup{(\ref*{M-eq:cancellation-bound})} gives $3.29\times10^{-8}$. Adding the filter norms and using the recursive direction bound gives $3.71\times10^{-6}$. For a sketched tangential test with a nonnormal left coefficient, these three values are $3.03\times10^{-3}$, $3.03\times10^{-3}$, and $3.89\times10^{-1}$. The direction term accounts for $3.03\times10^{-3}$ by itself. The contour estimate in the first test gives $14.3$ with elementary circular contour bounds. This illustrates how conservative a generic contour can be.

For \cref*{M-thm:syl-energy}, consider diagonal coefficients of orders 79
and 85, with spectra equally spaced in $[1,4]$ and $[2,6]$, respectively.
Two tangential steps starting from rank-two data give dimension four per
side. We use the same spaces for both projections and independent Gaussian
sketches with 50 rows. All errors in \cref{tab:projection-energy} are divided
by $\norm X_{\mathcal L}$. The measured change in projection is smaller than
the error already present in the Euclidean Galerkin approximation.
\begin{table}[htbp]
\caption{Energy errors on fixed trial spaces. The fourth column uses the square root of the projection term in \textup{(\ref*{M-eq:syl-energy})}.}
\label{tab:projection-energy}
\centering\small
\begin{tabular}{@{}rrrrr@{}}\hline
$\widehat s$ & Galerkin error & Sketched error & Change bound & Measured change \\ \hline
$3.46$ & $9.53\times10^{-3}$ & $9.79\times10^{-3}$ & $4.46\times10^{-3}$ & $2.23\times10^{-3}$ \\
\hline\end{tabular}
\end{table}

\subsection{Equal-budget direction comparison}
For \cref*{M-fig:direction-ablation}, the actual shifts on both sides
cycle through $8,32,128,512,2048,8192$. The sketches have 4640 rows and the
SGS1 update selects at most 116 columns on either side. The checkpoints follow
6, 18, 30, 42, and 49 expansions. We evaluate the original residual from a
Householder factorization of the physical residual factors. We measure the
forward error terms in \textup{(\ref*{M-eq:syl-error})} on the same block of 32 Gaussian
probes, with norms divided by the norm of the reference action. The ADI
reference has relative residual $3.00\times10^{-14}$ and we use a lower bound
$s_*\approx0.481$ for the Sylvester separation. This gives a bound
of $1.38\times10^{-8}$ in the reported probe units for the reference error.
The measurements take place outside the prescribed iteration budget.

\section{Full-order stability on Chipcool1}\label{sec:chip-stability}
In the normalized coordinates of \cref*{M-sec:chipcool}, the matrix
$K=-\sym(A)$ admits a sparse Cholesky factorization. We verify the full-order
closed loop with $P=X+\eta I$, where $X=UYU^T$ is the computed approximation. The closed-loop state matrix in these coordinates is similar to the descriptor closed-loop state matrix scaled by $1/t_0$, so the two have the same stability.
Direct expansion gives
\[
 -\widehat A_{\rm c}^TP-P\widehat A_{\rm c}
 =2\eta K-AX-XA^T+2XCC^TX+\eta(XCC^T+CC^TX).
\]
The terms following $2\eta K$ have their column spaces in
$\range([U,AU,C])$. If $J=[U,AU,C]$ and those terms are written as $J B_0 J^T$,
then the nonzero eigenvalues of $K^{-1/2}J B_0J^T K^{-1/2}$ agree with
those of $R_0B_0R_0^T$, where $R_0^T R_0=J^T K^{-1}J$. This follows by using
an orthogonal basis for the columns of $K^{-1/2}J$. Thus $P\succ0$ and a
positive lower bound for the normalized Lyapunov inequality can be checked
with sparse solves and small matrices. The implementation tries positive
values of $\eta$ and checks the residual of each sparse solve used to form the
Gram matrix. These certificate computations take place after the timed
iteration. The archive records the computed margins and relative sparse-solve residuals for all repetitions. These numerical checks evaluate the Lyapunov inequality in floating point.
\section{Shift selection in the full-block comparison}
The full-block baseline in the main paper uses the continuous shift rule of Nie and Dai \cite{NieDaiBRA}. For the convection--diffusion problem we estimate each operator's extreme singular values, use bounded scalar optimization on the negative residual score, and compare the interior candidate with both endpoints. The solve time includes estimating the bounds. We use $\norm{FG^T}_F$ in the stopping rule to match the accuracy target of the tangential runs. Algorithm~4.1 in the reference uses $\norm{F}_F\norm{G}_F$.

A BRA(5) variant keeps its initial shifts, then scores the 49-point test grid at each refresh and maps the winner to the six-shift solve menu. One run per grid gives solve times of 1.74 and 172.1 seconds, with verified residuals of $7.57\times10^{-8}$ and $3.99\times10^{-8}$ at dimensions 416 and 1664, respectively. On the large grid the total is 328.7 seconds, including 156.6 seconds for the same single-thread Householder residual check.

\paragraph{Forcing with a prescribed frequency band}
For Table~\ref*{M-tab:forcing-modes}, number the sine frequencies $j=0,\ldots,n-1$ in increasing order. The narrow band consists of $\lfloor0.44n\rfloor\le j<\lfloor0.59n\rfloor$. For each side draw independent standard Gaussian coefficients, set coefficients of the narrow channels outside the band to zero, and orthonormalize the columns in sine coordinates with the narrow channels first. Apply the orthonormal inverse sine transform and multiply each factor by $32^{-1/4}$. The resulting right-hand side has Frobenius norm one and 32 equal singular values. We use seed 29, SGS1 budget 864 with 4320 sketch rows and selection depth at most 216, and BRA budget 1952. The opposite sides draw independent factors. In the fixed-interval SGS1 controls the scheduled dimensions are $32+8kj$, $j=1,2,\ldots$, for $k=5,10,20$. The twenty-step interval matches the BRA(5) checks. Both methods check at the dimension budget if reached. Dimension counts the accepted long basis columns. The sketches and work arrays also contribute to peak memory.

\bibliographystyle{siamplain}
\bibliography{references}